\documentclass[12pt]{amsart}
\usepackage[utf8]{inputenc}
\usepackage{amsmath,amssymb,microtype}
\usepackage[a4paper,margin=23mm]{geometry}
\usepackage[hidelinks]{hyperref}
\hypersetup{pdftitle={The endpoint k-linear restriction estimate in R\string^n},
 pdfauthor={Faruk Temur},pdfsubject={Fourier restriction for transverse curved hypersurfaces},
 pdfkeywords={Fourier restriction, multilinear estimates, curvature, polynomial partitioning, wave packets}}

\newtheorem{theorem}{Theorem}[section]
\newtheorem{proposition}[theorem]{Proposition}
\newtheorem{lemma}[theorem]{Lemma}
\newtheorem{corollary}[theorem]{Corollary}
\theoremstyle{remark}
\newtheorem{remark}[theorem]{Remark}
\numberwithin{equation}{section}

\newcommand{\R}{\mathbb R}
\newcommand{\dist}{\operatorname{dist}}
\newcommand{\spn}{\operatorname{span}}
\newcommand{\ang}{\operatorname{ang}}
\newcommand{\dd}{\,d}
\newcommand{\one}{\mathbf1}
\newcommand{\T}{\mathcal T}
\newcommand{\pc}{p_{\mathrm c}}
\newcommand{\Pf}{\mathcal P(f)}
\newcommand{\cA}{\mathcal A}
\newcommand{\cF}{\mathcal F}
\newcommand{\br}[1]{\langle #1\rangle}
\newcommand{\lip}{\operatorname{Lip}}
\newcommand{\weight}{\mathcal W}
\newcommand{\propag}{\mathcal U}
\newcommand{\energy}{\mathsf E}

\allowdisplaybreaks[2]
\title[The  $k$-linear restriction estimate]{The endpoint $k$-linear restriction estimate for curved surfaces in  $\mathbb R^n$}
\author{Faruk Temur}
\date{December 24, 2026.}
\begin{document}
\begin{abstract}
We prove the endpoint $k$-linear extension estimate for square integrable
functions on transverse curved hypersurfaces in $\R^n$, $2\le k<n$.
This gives all the estimates in the sharp range
$2(n+k)/(k(n+k-2))\le p\le\infty$ for the product of the extensions.
We assume that the shape operators compressed to the common orthogonal
complement of the normals are nonsingular and that their positive and
negative indices are unequal. The latter condition is automatic for odd
$n-k$. In particular we obtain the full range of exponents for transverse
patches of the paraboloid and of the light cone. We use polynomial
partitioning, a comparison of local averages by means of the heat
equation and a refinement of the extension estimate which measures
concentration near Lipschitz graphs.
\end{abstract}
\maketitle

\section{Introduction}\label{intro}

Let $S_i$, $1\le i\le k$, be compact smooth hypersurface patches in
$\R^n$, each lying in the interior of a slightly larger smooth patch.
Denote surface measure on $S_i$ by $\sigma_i$ and put
\[
 E_i f_i(X)=\int_{S_i}e^{iX\cdot\zeta}f_i(\zeta)\dd\sigma_i(\zeta),
 \qquad X\in\R^n.
\]
We are interested in determining the exponents $p$ for which
\begin{equation}\label{range}
  \left\|\prod_{i=1}^k E_i f_i\right\|_{L^p(\R^n)}
            \le C_p\prod_{i=1}^k\|f_i\|_{L^2(S_i)} .
\end{equation}
Throughout the article $2\le k<n$ and
\[
       m=n-k,\qquad \pc=p(n,k)=\frac{2(n+k)}{k(n+k-2)}.
\]
We use the exponent of the product. Thus the corresponding exponent
for the geometric mean of the absolute values of the extensions is
$k\pc$.

Write $N_i$ for a smooth unit normal to $S_i$ and $A_i=-dN_i$ for
the shape operator. We identify tangent spaces with linear subspaces of
$\R^n$. For every choice of $\zeta_i\in S_i$, $1\le i\le k$, let
\[
 W=\spn\{N_1(\zeta_1),\ldots,N_k(\zeta_k)\}^{\perp},
       \qquad B_i=\pi_W A_i(\zeta_i)|_W ,
\]
where $\pi_W$ denotes orthogonal projection onto $W$. We make the
following assumptions, uniformly in the choice of the points,
\begin{align}
 |N_1(\zeta_1)\wedge\cdots\wedge N_k(\zeta_k)|&\ge\nu>0,
                                                       \label{trans}\\
 |B_i v|&\ge\kappa_1 |v|,\quad v\in W,\quad 1\le i\le k,
                                                       \label{invert}
\end{align}
with $\kappa_1>0$. By \eqref{trans}, $\dim W=m$, and $W$ is
contained in each of the tangent spaces. The operators $B_i$ are
self-adjoint on $W$. When $m$ is even we assume in addition that
\begin{equation}\label{signature}
        n_+(B_i)\ne n_-(B_i),\qquad 1\le i\le k,
\end{equation}
where $n_+$ and $n_-$ count the positive and negative eigenvalues,
respectively, with multiplicity. Our assumptions are independent of
the orientations chosen for the normals.

\begin{theorem}\label{main}
Let $2\le k<n$. Suppose that \eqref{trans} and \eqref{invert} hold
and, in case $n-k$ is even, that \eqref{signature} holds.
Then for arbitrary $f_i\in L^2(S_i)$,
\begin{equation}\label{endpoint}
   \left\|\prod_{i=1}^k E_i f_i\right\|_{L^{\pc}(\R^n)}
             \le C\prod_{i=1}^k\|f_i\|_{L^2(S_i)} .
\end{equation}
\end{theorem}

\begin{corollary}\label{allp}
Under the hypotheses of Theorem~\ref{main}, the estimate
\eqref{range} holds precisely for
\[
                   \frac{2(n+k)}{k(n+k-2)}\le p\le\infty .
\]
The same constant can be used throughout this interval.
\end{corollary}

\begin{proof}
We first point out that the endpoint implies all the other estimates.
Write $F=\prod_i E_i f_i$ and $\Pf=\prod_i\|f_i\|_{L^2(S_i)}$.
By the Cauchy--Schwarz inequality,
\[
       \|F\|_\infty\le C_\infty\Pf,\qquad
       C_\infty=\prod_i\sigma_i(S_i)^{1/2}.
\]
Consequently, for $\pc<p<\infty$,
\[
  \int_{\R^n}|F|^p\dd X
      \le \|F\|_\infty^{p-\pc}\int_{\R^n}|F|^{\pc}\dd X,
  \qquad
  \|F\|_p\le C_\infty^{1-\pc/p}C^{\pc/p}\Pf .
\]
This argument applies also when $\pc<p<1$. In particular,
$\max(C,C_\infty)$ suffices for every $p\in[\pc,\infty]$.

For the converse fix an interior point of each patch and use the
space $W$ at this tuple. The tangent plane of $S_i$ splits
orthogonally as $(T_{\zeta_i}S_i\cap W^\perp)\oplus W$. In a graph
parametrization over this plane take a box of widths $c/R$ in
the first $k-1$ directions and $c/\sqrt R$ in the remaining $m$
directions, centered at the origin. Let $f_i$ be the normalized
indicator of its image on $S_i$. The surface measure of this image
is comparable to $R^{-(n+k-2)/2}$. On the set
\[
          |\pi_{W^\perp}X|\le R,\qquad |\pi_W X|\le\sqrt R
\]
the phase after subtraction of $X\cdot\zeta_i$ is $O(c+c^2)$.
Indeed the graph in the normal direction vanishes to second order
at the origin. Taking $c$ sufficiently small and using the real
part we get $|E_i f_i(X)|\gtrsim R^{-(n+k-2)/4}$ for every $i$ on
this same set. Its measure is comparable to $R^{(n+k)/2}$.
Thus for finite $p$, \eqref{range} implies
\[
                  R^{(n+k)/(2p)-k(n+k-2)/4}\lesssim 1 .
\]
Letting $R$ tend to infinity proves $p\ge\pc$.
\end{proof}

\begin{corollary}\label{quadrics}
Let \eqref{trans} hold. If the second fundamental form on each patch
is definite, or if the $S_i$ are patches of the same light cone away
from the vertex, then \eqref{range} holds if and only if
$\pc\le p\le\infty$. In particular this applies to the elliptic
paraboloid and the sphere.
\end{corollary}
\begin{proof}
The restriction of a definite form to $W$ is definite. For the cone
the second fundamental form is semidefinite and its kernel is the
generating line. For example on the upper sheet a generator
$(\omega,1)$ has inner product $1-\omega\cdot\omega'$ with the
normal $(-\omega',1)$ at another generator. This can vanish only
when the normals are parallel. The same argument applies to
either sheet by reversing the generators if necessary. Since $k\ge2$,
\eqref{trans} therefore excludes the kernel from $W$. The restricted
forms are definite and compactness gives the uniform bound in
\eqref{invert}.
\end{proof}

\subsection*{Comparison with earlier results}
In the bilinear case $\pc=(n+2)/n$. The estimates for the cone
and the paraboloid, apart from the endpoints, were proved by Wolff
\cite{Wolff} and Tao \cite{Tao}, respectively. For the endpoints
see Tao \cite{TaoCone} for the cone and Lee \cite{Lee} and Yang
\cite{Yang} for the paraboloid. We will use the same argument for
$k=2$ as for higher values of $k$.

Bennett, Carbery and Tao \cite{BCT} proved the local estimate at the
exponent $2/(k-1)$ with an arbitrarily small power loss in the
radius, assuming transversality. The difference between this exponent
and the one in Theorem~\ref{main} is
\[
               \frac2{k-1}-\pc=\frac{2(n-k)}{k(k-1)(n+k-2)} .
\]
Thus one expects to take advantage of curvature precisely when
$k<n$. For the exponent $\pc$ and estimates apart from the endpoint
for certain classes of surfaces see Bejenaru \cite{BejMulti}.
Bejenaru subsequently treated the case $k=n-1$ in terms of the
shape operators \cite{Bej}. We considered $k=n-2$ in \cite{Temur}.
See also Tacy \cite{Tacy} for a different approach to the local
problem.

There is a simple relation between the curvature conditions in
\cite{Bej,Temur}. In fact, for $v\in W$,
\[
 |N_1\wedge\cdots\wedge N_k\wedge A_i v|
       =|N_1\wedge\cdots\wedge N_k|\,|B_i v|.
\]
Consequently under \eqref{trans}, condition (1.5) of \cite{Bej}
is equivalent to \eqref{invert}, which for $m=2$ is condition
(1.4) of \cite{Temur}. Condition \eqref{signature} is an additional
hypothesis for the endpoint. When $m=2$ it requires definiteness.
For $m=4$ it allows also the signatures $(3,1)$ and $(1,3)$.

Here is the form of \eqref{signature} we will use. For $m=2b$
there is a constant $c_0>0$ such that
\begin{equation}\label{noniso}
 \inf_{\substack{U\subset W\\ \dim U=b}}
       \max_{\substack{e\in U\\ |e|=1}}|\langle B_i e,e\rangle|
                      \ge c_0,\qquad 1\le i\le k.
\end{equation}
Indeed, for an invertible real symmetric form the largest dimension
of a subspace on which the quadratic form vanishes identically is
the smaller of its two indices. To see this, write the form as
$|x_+|^2-|x_-|^2$. Both coordinate projections are injective on
such a subspace, and pairing the coordinates of the two signs
attains the smaller dimension. This proves the equivalence of
\eqref{signature} and \eqref{noniso} by compactness.

For clarity we give some special values of the exponent.
\[
 \begin{array}{c|cccc}
  k&2&3&n-2&n-1\\ \hline
  \rule{0pt}{16pt}
  \pc &\dfrac{n+2}{n}&\dfrac{2(n+3)}{3(n+1)}
       &\dfrac{2(n-1)}{(n-2)^2}&\dfrac{2(2n-1)}{(n-1)(2n-3)}
 \end{array}
\]
In particular the trilinear exponents in dimensions four, five and
six are $14/15$, $8/9$ and $6/7$, respectively.

\subsection*{Outline of the proof}
We explain the difficulty with lowering the degree of multilinearity
in the argument of \cite{Temur}. Suppose all $k$ families of tubes
are nearly tangent to a set of dimension $s$. Partitioning with
polynomials of degree $D$ produces about $D^s$ cells, whereas a tube
meets at most $O(D)$ of them. Thus one expects to have a fraction
$O(D^{1-s})$ of each of the squared norms in a typical cell. At the
endpoint the resulting power of $D$ in the estimate of the integral is
\[
          s-(s-1)\frac{k\pc}{2}
                      =\frac{n+k-2s}{n+k-2}.
\]
At $s=k+1$ this is already positive for $k\le n-3$. It is therefore
necessary to take advantage of tangency at several different dimensions.

We do this by comparing averages of squares of waves at successive
scales. The comparison is made for a different localization in
frequency at each step. The loss depends on how many directions
remain after the restrictions on the normals have been imposed.
Using the determinant form of the multilinear Kakeya estimate we
sum the resulting bounds over cubes. A tube which stays close to
a lower dimensional set for a short time gives a gain in this
summation. If it stays close for a long time we use concentration
of the corresponding wave near a spatial graph.

There are two reasons for keeping track of this concentration.
First, at $2s=n+k$ the power in the cellular estimate vanishes,
and so does the gain for short intersections. In this case we
pass to a smaller ball, retaining the directions perpendicular to
the graph and certain times of intersection. An uncertainty
estimate shows that the energy near a subsequent graph is small
if suitable height directions of the two graphs have a nonzero
pairing under the shape operator. We use \eqref{noniso} only to
bound the number of times this step can be repeated without such
a pairing. Secondly, we need to pass from estimates on balls to
the estimate on the whole space at the same exponent. The same
uncertainty estimate gives a decomposition of each input into two
parts. One part contributes a bounded amount on a given ball and
the other contributes a bounded amount outside a fixed enlargement
of the ball. The sum of the squares of their norms is at most
the square of the original norm. This last fact allows us to use
a ball containing only a small fixed fraction of the mass of the
product.

We prove the uncertainty and separation estimates in
Sections~\ref{uncsec} and~\ref{propsec}. In Section~\ref{finalstep}
we state the refined estimate on a ball and deduce the global
estimate from it. Sections~\ref{packsec}--\ref{childsec} concern
wave packets and the passage to a smaller ball.
Sections~\ref{heatsec} and~\ref{anglesec} give the comparison of
averages and the summation over cubes. We complete the proof by
polynomial partitioning in Sections~\ref{part}--\ref{closing}.
In Section~\ref{quantsec} we discuss what can be proved without
\eqref{signature}.

\subsection*{Notation and choice of coordinates}
For the remainder of the proof write
\[
        p=\pc,\qquad a=\frac p2,\qquad
        \sigma=ka-1=\frac2{n+k-2}.
\]
Thus $1/k<a<1/(k-1)$. We use the following observation also for
$k=2$. By the triangle inequality in $L^{ka}$ and $2/k\le1$,
\begin{equation}\label{summation}
 \left\|\sum_j u_j\right\|_p^{2/k}
    =\left\{\int\left|\sum_j u_j\right|^p\right\}^{1/(ka)}
    \le \sum_j\big\||u_j|^{2/k}\big\|_{ka}
    = \sum_j\|u_j\|_p^{2/k}.
\end{equation}
Consequently any geometric decay in a dyadic summation of
$p$th powers suffices. On disjoint sets we add integrals directly.
We put $\br X=(1+|X|^2)^{1/2}$ and denote the indicator of a
set $A$ by $\one_A$. Implicit constants may depend on the
dimension and on the fixed geometry.

By compactness the assumptions persist on slightly larger patches.
Extend the inputs by zero and subdivide into sufficiently small
charts. By \eqref{summation} we may fix a tuple of charts.
Write $n_i$ for their central unit normals, $V_0$ for the span
of these normals and $W_0=V_0^\perp$. Choose a unit vector in
$V_0$ having nonzero inner product with each $n_i$ as the time
direction. In orthonormal coordinates write
\[
    X=(z,t),\qquad z=(x,y)\in\R^{k-1}\times\R^m,\qquad
    W_0=\R^m_y .
\]
Orient the normals upwards and write the graphs as
$(\omega,h_i(\omega))$, $\omega=(\xi,\eta)$, with central
frequencies $\omega_i^0$. Then
\[
 V_i=-\nabla h_i,\qquad
 N_i=\frac{(V_i,1)}{\sqrt{1+|V_i|^2}},\qquad
             \nabla_\eta h_i(\omega_i^0)=0 .
\]
The tangent lift of a vector in $W_0$ has zero time component
at the center. Differentiating the normal there gives
\[
      H_i:=\partial^2_{\eta\eta}h_i(\omega_i^0)
             =\sqrt{1+|\nabla h_i(\omega_i^0)|^2}\, B_i
\]
with $B_i$ evaluated at the central tuple. In particular $H_i$
is nonsingular. A common fixed rescaling of time allows us to
assume $|V_i|\le1$ on the enlarged charts. It multiplies the
$h_i$ by a common positive constant and preserves $W_0$ and
the assumptions at the central tuple. All subsequent calculations
are made for the rescaled graphs, shrinking the charts if necessary.

Extend each $h_i$ smoothly to $\R^{n-1}$ with bounded derivatives
of positive order. Use the unitary spatial Fourier transform and put
\[
  \propag_i(t)f_i(z)=(2\pi)^{-(n-1)/2}
     \int_{\R^{n-1}}e^{i(z\cdot\omega+t h_i(\omega))}
                            \widehat f_i(\omega)\dd\omega .
\]
We have absorbed the surface density and the Fourier normalization
in the new datum. Its $L^2(\R^{n-1})$ norm is comparable to the
$L^2(S_i)$ norm of the original datum. Choose smooth cutoffs
$0\le\chi_i\le1$ equal to one on the charts in question with support
in their enlargements, leaving a fixed margin. Put
$\widetilde E_i f_i(z,t)=\propag_i(t)\chi_i(D_z)f_i(z)$.
Let $A(R)$ be the least constant, taken at least one, in
\begin{equation}\label{localconstant}
      \int_{B_R}\prod_{i=1}^k|\widetilde E_i f_i|^p\dd X
                   \le A(R)\prod_{i=1}^k\|f_i\|_2^p
\end{equation}
for all balls of radius $R$ and arbitrary $L^2(\R^{n-1})$ data.
It is finite on bounded ranges of radii. Our aim is to bound it
independently of $R$. The charts, the time axis and the space $W_0$
are kept fixed throughout the induction.

\section{A Fourier estimate for Lipschitz graphs}\label{uncsec}

In the argument below one wave may be concentrated near two different
graphs at two different times. After a change of variables the first
condition localizes the position near a graph and the second
localizes the frequency near another graph. We need a gain when
the two scales differ. It will be important that the graphs can be
chosen after the wave packets are selected.

Use a splitting $\R^{n-1}=\R^{n-2}\times\R$, writing $(u,v)$
for positions and $(\xi,\eta)$ for frequencies. The graphs under
consideration are $v=F(u)$ and $\eta=G(\xi)$.

\begin{lemma}\label{unc}
There exists $\kappa>0$ depending only on dimension such
that, if both Lipschitz constants are at most $\kappa$,
$1\le r\le s$ and $H\ge1$, then
\begin{equation}\label{ug}
  \|\one_V\cF^{-1}\one_W\|_{2\to2}
      \le C H(r/s)^{1/4}.
\end{equation}
Here $V$ is the part of $|v-F(u)|\le Hr$ in a cube of side $C's$,
and $W$ is the part of $|\eta-G(\xi)|\le H/s$ in a cube of side
$C'/r$. The constant may depend on $C'$.
\end{lemma}
\begin{proof}
For fixed displacements from the two graphs the kernel on the
base spaces, up to separate unit-modulus factors, is
\[
             e^{i(u\cdot\xi+F(u)G(\xi))}.
\]
On the spatial cube we can subtract a constant from $F$ and
truncate its values by projection to an interval, so that
$\|F\|_\infty\le C''s$. Subtracting a constant is a modulation
of the input. Fix this uniform bound and take $M(B)$ to be the supremum of full $L^2_u$
operator norms of this last kernel over such $F$, over $\lip G\le\kappa$, and over inputs
supported where $G$ ranges over an interval of length $B$. One may
start with compactly supported inputs. Recentering $G$ is an
output modulation. Expanding $e^{iFG}$ after recentering
gives $M(B)\lesssim\exp(C s B)$ by Plancherel.

We show $M(B)\lesssim(1+sB)^{1/4}$. Choose a large integer $N$.
Divide the range interval into intervals of length $B/N$ and denote the
resulting outputs by $v_j$, their sum by $v$, and their inputs
by $g_j$, with sum $g$. Assign common endpoints to just one of the intervals.
Take a Schwartz function $w$ of $L^2$
norm one with Fourier support in the unit ball and let $w_L$ be
its $L^2$ dilation to length $L=N/B$. In
$w_L(u-u_0)v(u)$ replace $F(u)$ by $F(u_0)$ and call the result
$V(u_0,u)$. Its difference from the original windowed output has
$L^2_{u_0,u}$ norm at most
\[
                       C\kappa N M(B)\|g\|_2.
\]
In fact, center $G$ at the parent center throughout. Fix $z=u-u_0$,
interpolate $F(u)$ with $F(u-z)$ and differentiate in the
interpolation parameter. The inserted $G$ on the input costs
$O(B)$, the output difference costs $\kappa |z|$, and the
interpolating functions obey the same bounds. Integrate with
$|w_L(z)|^2$. For each child separately the same proof costs
$C\kappa M(B/N)\|g_j\|_2$, by recentering at the child center.
For this last comparison only the \emph{norm} of the frozen
child is needed, so the different constant modulations do not
affect the argument.

For fixed $u_0$ the frozen windowed children have bounded frequency
overlap. Indeed their $\xi$ supports before windowing have $G$
in distinct small intervals, and enlargement by $B/N$ changes $G$
by at most $\kappa B/N$. Plancherel in $u$ and integration in $u_0$
therefore give
\[
 M(B)\le C(1+\kappa)M(B/N)+C\kappa N M(B).
\]
Here $\int |w_L(u-u_0)|^2\dd u_0=1$ recovers the unwindowed
norm. The constants are independent of $N$. Choose $N$ large and then
$\kappa$ small so the recurrence factor is at most $N^{1/4}$
after absorption. Iterating to $sB\le1$ proves the claim.
This use of the range of $G$ keeps the exponent independent of
the base dimension.

On the original frequency cube we can take $B=C/r$. Integrating
in the graph displacements by Cauchy--Schwarz costs at most
$C(Hr)^{1/2}(H/s)^{1/2}$, proving \eqref{ug}. Here the
change to graph displacements is a translation on every fibre,
so no Jacobian bound beyond Fubini is needed.
\end{proof}

\section{Localization near graphs and separation of balls}\label{propsec}

In estimating the extension on a smaller ball we will replace
the original input by a sum of some of its wave packets. We thus
need to allow a sequence of such selections in measuring the
concentration of an input. We first specify the class of operators
which will include these selections. The estimate for two distant
balls is Lemma~\ref{sep} below.

\subsection*{A frame at scale \texorpdfstring{$r$}{r}}

Fix one family and suppress its index. Write $\propag(t)=e^{it h(D)}$.
In weights it is useful to extend the velocity $V=-\nabla h$
from the enlarged chart in a particular way. Take its affine
linearization at the center, add the Taylor remainder multiplied
by a smooth cutoff on twice the chart, and use the resulting
map everywhere in the weights. Its perturbation from the
linearization has arbitrarily small Lipschitz constant if the
chart is small. This extension need not agree with the velocity
of the extended $h$ away from the patch. We use long-time
propagation only on frequencies within the patch.

Use a Parseval frame at scale $r\ge1$, with elements $g^r_{u,\omega}$
localized at $u\in r\mathbb Z^{n-1}$ and $\omega\in r^{-1}\mathbb Z^{n-1}$.
They are fixed Schwartz functions after translation, modulation and
$L^2$-normalized rescaling, with Fourier support in
$|\zeta-\omega|\le C/r$. To construct it choose a smooth function
$\psi$ supported in $(-\pi,\pi)^{n-1}$ with
$\sum_{j\in\mathbb Z^{n-1}}|\psi(\cdot-j)|^2=1$. With unitary
Fourier transform set
\[
 \widehat{g^r_{u,\omega}}(\zeta)
     =(r/(2\pi))^{(n-1)/2}e^{-iu\cdot(\zeta-\omega)}
                              \psi(r(\zeta-\omega)).
\]
Parseval on the rescaled box, followed by the squared partition
of unity, gives the isometry
$c_r(f)=(\langle f,g^r_{u,\omega}\rangle)_{u,\omega}$.
In particular $c_r^*c_r=I$.
We call a bounded linear operator $M$ an admissible selection
operator at scale $r$ if
\begin{equation}\label{mask}
 |\langle M g^r_{u,\omega},g^r_{u',\omega'}\rangle|
 \le C_* (1+|u-u'|/r+r|\omega-\omega'|)^{-1000n}.
\end{equation}
Here $C_*$ is a fixed large constant, chosen to cover the normalized
operators in the packet construction below. It does not depend on a
partition degree or a radius ratio. Such operators are bounded on $L^2$
by Schur's test. The identity and fixed smooth frequency cutoffs have
the bound. A mask in what follows means any operator satisfying
\eqref{mask}. Conjugating by $\propag(v)$ for $|v|\le C r^2$ preserves it with
a changed constant. Indeed a frame atom propagates to a uniformly
Schwartz envelope centered at $u-v\nabla h(\omega)$ at scale $r$,
with unchanged frequency center. This follows by Taylor expansion in
$r(\zeta-\omega)$ and integration by parts. Insert Parseval frames
on both sides of $M$, use the Lipschitz bound on $\nabla h$, and sum
the rapidly decreasing entries. These arguments also apply to the
adjoints.

\subsection*{Vertical directions and the shear}
Write $\pi_U$ for orthogonal projection onto $U$. An allowed
spatial graph has a height space $U\subset W_0$ of dimension
strictly larger than $m/2$ and an equation
\[
          \pi_U z=F(\pi_{U^\perp}z),\qquad \lip F\le\kappa_0 .
\]
The orthogonal complement here is in spatial coordinates.
Use $d_{U,F}(z)=|\pi_U z-F(\pi_{U^\perp}z)|$. In the scalar
case $U=\R e$ we identify heights with real numbers and
write
\[
         d_{e,F}(z)=|z\cdot e-F(\pi_{e^\perp}z)|.
\]
Although scalar graphs need not themselves be allowed, each
unit vector $e\in U$ gives a scalar graph with distance
bounded by $d_{U,F}$, by taking the $e$ component of $F$
and ignoring the coordinates in $U\cap e^\perp$.

Let $B_0=\pi_{W_0}dV|_{W_0}$ at the center. This is $-H_i$
from Section~\ref{intro}. Given two allowed height spaces $U,U'$ for
one family, there are unit vectors $e\in U$ and $e'\in U'$
with
\begin{equation}\label{pair}
                       |e'\cdot B_0 e|\ge c>0 .
\end{equation}
In fact $B_0 U$ and $U'$ intersect nontrivially by their
dimensions. Choose $e$ with $B_0 e\in U'$ and normalize its
image. This uses only \eqref{invert}. The two scalar heights
needed for propagation can point in different directions.

Here is the corresponding Fourier estimate. Take any pair
satisfying \eqref{pair}. Use the scalar spatial splitting
$(u,v)$ along $e^\perp$ and $e$, with dual variables
$(\xi,\eta)$. In this splitting the component of the extended
velocity along $e'$ has the form
\[
    e'\cdot V(\xi,\eta)
      =b+C\xi+B\eta+\mathcal R(\xi,\eta),\qquad
   B=e'\cdot B_0e,\qquad \lip\mathcal R\le\epsilon_0 .
\]
For $\tau\ne0$ and fixed $z$ consider a target
scalar graph in direction $e'$ of small Lipschitz constant.
Impose
\begin{equation}\label{sheartarget}
                d_{e',G}(z+\tau V(\xi,\eta))\le h_* .
\end{equation}
Make the paired changes
\[
     \xi'=\xi,\quad \eta'=\eta+B^{-1}C\xi,\qquad
     u'=u-(B^{-1}C)^t v,\quad v'=v .
\]
They preserve the Fourier pairing and Lebesgue measure.
After division by $\tau B$ the signed quantity in
\eqref{sheartarget} is $\eta'$ plus a constant plus a
Lipschitz perturbation of seminorm $O(\epsilon_0+\kappa_0)$.
Its zero set is a graph over $\xi'$ by contraction, of
Lipschitz constant at most $\kappa$ in Lemma~\ref{unc}.
The indicated frequencies lie within $C h_*/|\tau|$ of the graph.
The starting spatial graph $v=F(u)$ stays a small Lipschitz
graph after the paired change, by solving
$v=F(u'+(B^{-1}C)^t v)$ by contraction. The distance
to the new spatial graph is at most the old vertical distance
divided by $1-\kappa_0\|B^{-1}C\|$, which we take at least
$1/2$ in the denominator. These statements hold
for sufficiently small $\epsilon_0,\kappa_0$ uniformly when
the lower bound in \eqref{pair} is fixed. Cubes map into
comparable cubes. We may therefore apply Lemma~\ref{unc}
to these two strips. No simultaneous shear for different
inputs is needed.

\subsection*{A change of scale}
Take $D\ge1$ and $D/\Lambda\le|\tau|\le C'D$, $\Lambda\ge1$.
Use a pair satisfying
\eqref{pair}. For two scalar graphs in those directions set
\[
       d_1(z)=d_{e,F}(z),\qquad
       d_2(z,\omega)=d_{e',G}(z+\tau V(\omega)).
\]
Put, for $1\le r\le\sqrt D$,
\begin{align*}
 W_r(u,\omega)&=(1+d_1(u)/r)^{10}(1+r d_2(u,\omega)/D)^{-10},\\
 J_r(f)&=\| W_r c_r(f)\|_{\ell^2}.
\end{align*}
At scale $r$ the ratio of any two weights is bounded by $C$ times
the twentieth power of one plus the distance in \eqref{mask}.
Here $r^2\le D$ is used. Thus $J_r(Mf)\le C J_r(f)$ for every
admissible operator, also after the conjugations above.

In $W_r$ the first factor penalizes distance from the initial graph.
The second factor decreases away from the frequencies whose
trajectories meet the target graph. On increasing the scale the
only difficulty arises when the first distance is small at the
smaller scale and the second distance is small at the larger scale.
This is where Lemma~\ref{unc} applies.

\begin{lemma}\label{scale}
There is a fixed $\theta>0$ such that whenever
$1\le r\le s\le\sqrt D$,
\begin{equation}\label{J}
             J_s(f)\le C\Lambda(r/s)^\theta J_r(f).
\end{equation}
\end{lemma}
\begin{proof}
We give the block argument, since a scale-independent constant here
will be important. The matrix between the two frames is the overlap
matrix $c_s c_r^*$. Group both its inputs and outputs in product cubes
of spatial side $s$ and frequency side $1/r$, using the same grids.
Only boundedly many neighboring frequency blocks can interact by
Fourier support. For spatial block distance $d$ in units of $s$, the
unweighted block norm is at most $C_N(1+d)^{-N}$. Indeed synthesis
from either block has $L^2$ norm at most one and has a tail of this
size outside a cube enlarged by $1+d$ about its center. To verify
the tail, at frame scale $l=r$ or $s$, multiplication by
$(z-u_*)^\alpha/s^{|\alpha|}$ about the block center $u_*$ preserves
a bounded synthesis norm. Expand the polynomial about the individual
centers. This gives a finite number of Schwartz windows with bounded
coefficient multipliers and summable Gram rows by integration by parts.
Taking sufficiently many moments proves the assertion.

Let $M=s/r$. For any input and output indices in the indicated blocks,
the spatial factors of $W_s/W_r$ have ratio at most
\[
 C(1+d)^{10}
 \left(\frac{1+d_1(u)/s}{1+d_1(u)/r}\right)^{10}.
\]
For the other factors use
\[
 1+r d_2(u,\omega)/D\le
 C(1+d)(1+r d_2(u',\omega')/D).
\]
Indeed $|\omega-\omega'|\lesssim 1/r$ and $rs\le D$.
The total ratio is therefore $O((1+d)^{20})$. For a rectangular
block with row and column sets $I,J$ and
unweighted matrix $A_{IJ}$ we have
\[
 \|W_s A_{IJ} W_r^{-1}\|_{2\to2}
 \le\left(\sup_{i\in I,\,j\in J}\frac{W_s(i)}{W_r(j)}\right)
                                      \|A_{IJ}\|_{2\to2}.
\]
This follows by taking the two diagonal norms separately. Such estimates
can first be made on finite sets of indices and then passed
to the limit by unweighted synthesis and Fatou's lemma.

Take $H=M^{1/32}$. If $d_1(u)>Hr$ on the input, or if
$s d_2(u',\omega')/D>H$ on the output, the ratio gains $C H^{-10}$
by $(1+w/M)/(1+w)\le 2/H$ for $w\ge H$. The unweighted block bound then suffices.
The union of the two bad conditions is split into two disjoint
rectangles by excluding the first condition in the second.
In the remaining rectangular submatrix, input synthesis is
confined up to a norm error $O_N(H^{-N})$ to a cube of side
$C Hs$ and the strip $d_1(z)\le C Hr$. The cube assertion is
the moment bound above. For the strip split physical space into
cubes of side $r$. Synthesis from centers in one such cube to
a second cube has norm rapidly decreasing in the cube distance,
by the same moment bound uniformly in all frequencies. Outside
the enlarged strip only distances $\gtrsim H$ occur, so Schur
gives the assertion.

Output analysis uses only frequencies in a cube of side $C/r$
and a strip of thickness $C\Lambda H/s$ about one frequency
graph. Indeed freeze $u'$ at the output block center at cost
$O(s)$ in $d_2$. Enlarge for the frequency support $O(1/s)$
of each atom at cost $O(D/s)$ there. Since $s^2\le D$, the
strip assertion follows by the shear argument for
\eqref{sheartarget} with $h_*=CHD/s$.
Use Lemma~\ref{unc} after that shear, with its upper scale
$Hs$ and its thickness parameter $C\Lambda H^2$. The block
norm is bounded by
\[
  C\Lambda H^2 (r/(Hs))^{1/4}+C_N H^{-N}
                            \lesssim\Lambda M^{-1/8}.
\]
Combine this with the unweighted rapid decay in $d$, using the
geometric mean of the two bounds. The factor $(1+d)^{20}$ is absorbed
by taking $N$ large. Summation of block norms by Schur proves
\eqref{J}, for example with $\theta=1/32$.
\end{proof}

\subsection*{The family of tests}
Let $B=B(X_0,R)$ with $R\ge1$. A test starts with a sequence
of centers $X_j=(z_j,t_j)$ and radii $R_j$, where
\[
 R_0=R,\quad 1\le R_{j+1}\le R_j/2,\quad
 |X_{j+1}-X_j|\le 10R_j\quad(0\le j<d).
\]
We require the indicated separation of scales and control of the
centers. The balls need not be concentric or nested. At each $j<d$
apply a mask
$M_j$ admissible at $r_j=\sqrt{R_j}$, acting at time $t_j$.
Use exact propagation between these times. At the last scale apply
the spatial multiplier
\[
 L_d(z)=\chi_0((z-z_d)/R_d)
          \left(1+\frac{d_{U,F}(z)}{r_d}\right)^{-80},
 \qquad \lip F\le\kappa_0 .
\]
Here $U,F$ are any allowed height space and graph map. Thus
a test operating on the datum at time zero is
\[
 P=L_d \propag(t_d-t_{d-1})M_{d-1}\cdots \propag(t_1-t_0)M_0 \propag(t_0),
\]
with $L_0 \propag(t_0)$ when $d=0$. Here $0\le\chi_0\le1$ is smooth,
is one on the ball of radius $50$ and vanishes outside the ball
of radius $100$. For one mask the formula reads $L_1 \propag(t_1-t_0)M_0 \propag(t_0)$.
In particular every stage of a test is linear.
For a large fixed $C_1$ and a small fixed $\delta>0$ define
\begin{equation}\label{seminorm}
 \mathcal N_B(f)=\sup_P C_1^{-d}(R/R_d)^\delta \|Pf\|_2 .
\end{equation}
The power $(R/R_d)^\delta$ in \eqref{seminorm} is the gain
we will recover on restricting to a smaller ball. The constant
per selection makes the estimate independent of the number
of intermediate balls.
The test class uses the extension $h$ appropriate to the family under
consideration. We may increase $C_1$ at first so that
$\mathcal N_B(f)\le R^\delta\|f\|_2$. If $B'$ has radius $R'\le R/2$
and center within $10R$ of $X_0$, then
\begin{equation}\label{nest}
 \mathcal N_{B'}(\propag(-t_0) M \propag(t_0)f)
 \le C_1 (R'/R)^\delta\mathcal N_B(f)
\end{equation}
for every admissible $M$ at $\sqrt R$. The identity is allowed.
This is just concatenation.

\begin{lemma}\label{sep}
Let $B,B'$ have radii $R,R'\ge1$ and center separation
$D\ge C_0\max(R,R')$ for a sufficiently large fixed $C_0$.
For two tests of the same family with last radii $l,l'$ and numbers
of masks $d,d'$ we have, with any fixed smooth frequency cutoff
$\chi$ in the patch,
\[
 \|P\chi(D_z)Q^*\|_{2\to2}
 \le C^{1+d+d'} (l/D)^\beta(l'/D)^\beta
\]
for some $\beta>0$, where $P$ belongs to $B$ and $Q$ to $B'$.
Here $D_z$ denotes the spatial Fourier differentiation operator.
\end{lemma}
\begin{proof}
Start at the last point of one test and run its adjoint backwards.
Transport every intermediate mask to that last time by conjugation.
Its time shift is at most $20R_j$ by the geometric sum of radii.
Thus from $L_d$ towards the other test we encounter admissible
adjoint masks in order of increasing scales, with a fixed change
in the constant. Do the same on the other side. The operator between
the two lists is $\propag(\tau)\chi(D_z)$ with $\tau$ the signed separation
of the last times. Their space-time centers differ from the original
ones by at most $20(R+R')$ in total.

Suppose first $|\tau|\ge cD$ for a small fixed $c>0$. Start on the
side with last radius $l$ and use the sign of $\tau$ for propagation
towards the other side, taking adjoints if needed. In the
notation of Lemma~\ref{scale}, $\Lambda$ is now a fixed constant.
For $J_r$ choose the two
scalar projections satisfying \eqref{pair}. Use their graph
distances, which are dominated by the corresponding full
distances in the test multipliers.
At $r=\sqrt l$, the starting multiplier maps the unit ball to
$J_r\le C$. To check this, discard the decreasing frequency weight
and use that the frame norm with spatial weight
$(1+d_1(u)/r)^{10}$ is bounded by the corresponding weighted spatial
$L^2$ norm. This comparison in both directions follows by separating
spatial cubes of side $r$ as in Lemma~\ref{scale}, using the ratio of
the weights and summable off-diagonal decay for analysis and synthesis.
Across each mask the seminorm at that scale increases by at most a
constant. Apply Lemma~\ref{scale} between consecutive scales, ending
at $s=\sqrt D$. The resulting bound for $J_s$ is
\[
                 C^{1+d}(\sqrt l/\sqrt D)^\theta .
\]
On the other side run backwards from $Q$'s last spatial multiplier,
using only the spatial weight $(1+d_{e',G}(z)/r)^{10}$ and increasing
the scale up to $s$. Its norm is at most $C^{1+d'}$ by the same
weighted comparison and monotonicity in the scale.

At scale $s$ the matrix of $\propag(\tau)\chi(D_z)$ between the two frames
is bounded by
\[
 C_N(1+|u'-u-\tau V(\omega)|/s+s|\omega'-\omega|)^{-N}.
\]
This follows by the propagated atom calculation. When the atom
meets the cutoff, its center is within $O(1/s)$ of the patch, so
using $V$ changes the spatial center by $O(s)$. The factor
$(1+d_2(u,\omega)/s)^{10}$ is at most the final spatial weight
times a fixed power of the parenthesis, up to a constant, by the
Lipschitz condition. Weighted Schur and Parseval prove the bound
$C^{1+d+d'}(l/D)^{\theta/2}$. Reverse the two sides and take the
geometric mean to get $\beta=\theta/4$.

If $|\tau|<cD$, the spatial centers are separated by at least $D/2$.
Use the spatial weight
\[
  (1+\dist(u,B(z_d,100l))/\sqrt D)^{10}
\]
on the first side and the corresponding weight on the second.
Both are bounded at the starting multipliers and again cost a
constant at each mask. The two spatial balls are separated by at
least $D/3$ for $C_0$ large. If either frame center is farther
than $D/12$ from its spatial ball the reciprocal weight gives
$O(D^{-5})$. Otherwise the matrix itself has rapid decay
in $\sqrt D$, since the propagation displacement on the
cutoff is at most $D/12$ for $c$ small. Schur's test gives
the stronger gain $D^{-5}$.
\end{proof}

\section{Passage from a refined local estimate to the global estimate}\label{finalstep}

Fix the constants in the following order. Choose the small charts and
$\kappa_0$ as above. The packet construction in Section~\ref{packsec}
fixes $C_*$ in \eqref{mask}, independently of the geometric
partition parameters. Choose $C_1$ larger than the operator bounds
and the constant per mask of Lemma~\ref{sep}. Fix
$0<\delta<\min(\beta/2,1/100)$ and put
\[
 H_B(f)=\mathcal N_B(f)+R^{-20n}\|f\|_2,\qquad B=B(X_0,R).
\]
The last term will cover tails of the spatial windows.
We shall choose $q$ sufficiently small, with the preliminary
restriction $0<q\le q_0=1/(100n^3)$. One input is distinguished, denoted by index 1
after relabeling. We shall prove the following proposition in
Sections~\ref{packsec}--\ref{closing}.

\begin{proposition}\label{refine}
Assume the hypotheses of Theorem~\ref{main}. For inputs whose
Fourier supports are in small fixed charts with a margin inside their
enlargements, there exists $q$ as above such that
\begin{equation}\label{refined}
 \int_B\prod_i |\propag_i(t)f_i|^p
 \le C H_B(f_1)^q\|f_1\|_2^{p-q}\prod_{i=2}^k\|f_i\|_2^p .
\end{equation}
The same holds with any one index distinguished. In particular
the unrefined local loss is at most $C R^{\delta q}$.
\end{proposition}
The estimate $\mathcal N_B(f)\le R^\delta\|f\|_2$ by itself would
give a loss in the radius. To avoid this loss we will use the
seminorm to decompose the data separately for each ball. The
constant in the inequality for the sum of the squared norms in
the next proposition is important.

\begin{proposition}\label{split}
Assume Proposition~\ref{refine}. For a ball $B$ of radius
at least one and a unit datum in any family $i$ there is a splitting
$f=g+h$ with $\|g\|_2^2+\|h\|_2^2\le1$. Uniformly for other
inputs of norm at most one, the integral of the product to
power $p$ for the cutoff operators $\widetilde E_i$ is bounded by a fixed
constant on $B$ if $h$ is used and outside $C_0 B$ if $g$
is used. The enlargement $C_0$ is fixed.
\end{proposition}
\begin{proof}
Work with one input, omitting its subscript, and the smooth cutoff
$\chi(D_z)$ in $\widetilde E$. On the full input Hilbert space define
\[
 \mathcal K=\{h:\mathcal N_B(\chi(D_z)h)\le1\}.
\]
This is a closed convex balanced set containing a ball about zero.
Project the unit vector $f$ onto it in the Hilbert metric, calling the
projection $h$ and putting $g=f-h$. Then
\[
 \|g\|_2^2+\|h\|_2^2\le1,\qquad
 \sup_{k\in\mathcal K}|\langle g,k\rangle|
 \le\operatorname{Re}\langle g,h\rangle\le1 .
\]
Indeed the separating hyperplane inequality holds for every $k$
and we may rotate $k$ by a scalar of modulus one. By the bipolar
theorem $g$ belongs to the norm-closed absolutely convex hull of
\begin{equation}\label{dual}
      C_1^{-d}(R/l)^\delta\chi(D_z)^*P^*u,
       \qquad \|u\|_2\le1 ,
\end{equation}
with $P$ ranging over the tests for $B$ of last radius $l$ with $d$ masks.
Equivalently this follows by separating $g$ from the closed convex
hull and using the definition of $\mathcal K$. Take $0\le\chi\le1$.

The inside bound for $h$ follows from \eqref{refined}. For a ball
$B'$ at center distance $D\ge C_0\max(R,R')$ use Lemma~\ref{sep}
for the cutoff $|\chi|^2$. Every expression in \eqref{dual}, tested
by the seminorm at $B'$ after applying $\chi(D_z)$, costs at most
\[
 C(R/l)^\delta(R'/l')^\delta(l/D)^\beta(l'/D)^\beta
 \le C(R/D)^\beta .
\]
The decay per mask in the normalization absorbs both lists of
constants. Consequently $\mathcal N_{B'}(\chi(D_z)g)\le C(R/D)^\beta$.
Take dyadic annuli of distances $D_0\ge 2C_0R$, covering each by
a fixed number of balls of radius $c_0D_0\ge1$ for a sufficiently
small fixed $c_0$, increasing the starting multiple if needed.
The tails $(c_0D_0)^{-20n}$ in $H_{B'}$ are summable as well.
Apply \eqref{refined} and sum the geometric series with exponent
$\beta q$. This proves the assertion with an enlarged absolute
multiple of $B$.
\end{proof}

\subsection*{A small fixed fraction of the mass}
We now deduce Theorem~\ref{main} from Proposition~\ref{split}.
Let $A=A(R_*)$ be the constant in \eqref{localconstant}. On any
observation ball $\Omega$ of radius $R_*$ with unit inputs put
\[
   \mu(S)=A^{-1}\int_{\Omega\cap S}\prod_i |\widetilde E_i f_i|^p,
         \qquad \alpha=1/(ka)<1 .
\]
For any ball $B$ of radius at least one, split each datum by
Proposition~\ref{split}. We obtain
\begin{equation}\label{fraction}
    \mu(B)^\alpha+\mu((C_0B)^c)^\alpha
                           \le 1+C A^{-\alpha}.
\end{equation}
Indeed expand the product and use subadditivity of
$\|\cdot\|_p^{2/k}$, since $p\alpha=2/k$. On $B$ every term containing an $h_i$ contributes
$O(A^{-\alpha})$, by Proposition~\ref{split}. The same is true
on $(C_0 B)^c$ of every term containing a $g_i$. The two remaining terms are
bounded using $A$ on the original observation ball, with
no change of cutoffs. Their sum is bounded by
\[
   \prod_i\|g_i\|_2^{2/k}+\prod_i\|h_i\|_2^{2/k}
       \le \prod_i(\|g_i\|_2^2+\|h_i\|_2^2)^{1/k}\le1.
\]
The leading coefficient one is essential.

Choose $N$ such that $C_0B$ can be covered by $N$ translates
of $B$. Fix $\eta>0$ so small that $(N+1)\eta<\eta^\alpha/2$.
If $A$ is large choose data and $\Omega$ with
$\mu(\R^n)>1-\eta$. The maximum mass of a ball of radius $L$
varies continuously from zero to the full mass, by compact
support and absolute continuity. More explicitly, on a bounded
interval of radii the volume of the difference of two concentric
balls tends to zero uniformly in their center as the radii
coalesce, and the maximum is attained. Choose $L$ so the
maximum is $\eta$, and let $B$ attain it. For sufficiently
large $A$ we have $L\ge1$ by the uniform pointwise bound.
Then $\mu(C_0B)\le N\eta$. Since $x^\alpha\ge x$ for
$0\le x\le1$, the left side of \eqref{fraction} exceeds
$1+\eta^\alpha/2$, a contradiction for large $A$.
Thus $A(R_*)$ is bounded independently of $R_*$. Monotone
convergence and finite patch subdivision give Theorem~\ref{main},
subject only to Proposition~\ref{refine}.

\section{Wave packet decomposition}\label{packsec}

We specify the operators in the local decomposition. Arbitrary angular
selections at successive scales must be allowed in \eqref{seminorm}.
Denote a generic radius by $R$, put $r=\sqrt R$, and work about
the time $t_0$ of the center $X_0=(z_0,t_0)$. Write $v=t-t_0$.
Use the scale $r$ Parseval expansion of $\propag(t_0)f$.
For a frame frequency $\omega$ and spatial center $rj$ let
$c_{\omega,j}$ be the coefficient. The corresponding propagated
atom, apart from a constant phase of modulus one, is
\[
 r^{-(n-1)/2}e^{i(z\cdot\omega+v h(\omega))}
 A_\omega((z+v\nabla h(\omega))/r-j,v/R).
\]
The envelopes, multiplied by a smooth cutoff in $v/R$ equal to one on
$[-1,1]$ and supported in $(-2,2)$, have uniformly bounded Schwartz
seminorms. This follows by using the Taylor remainder
$r^2(h(\omega+w/r)-h(\omega)-\nabla h(\omega)\cdot w/r)$
in the fixed rescaled Fourier support.

Multiply the envelopes by a compact smooth partition of unity in
their spatial argument, translated by $u-j$, $u\in\mathbb Z^{n-1}$.
Group terms of the same $\omega,u$ into $U_T$, supported in
\[
 T=\{|z+v\nabla h(\omega)-ru|\le C r,\quad |v|\le 2R\}.
\]
Only tubes meeting $B$ are used. The expansion on $B$ is exact.
For a sufficiently large fixed integer $N_0$, larger than $10^5 n^3$
and the finite weight orders specified below, define
\[
 e_T=\left(\sum_j(1+|j-u|)^{-N_0}|c_{\omega,j}|\right)^2 .
\]
Then $\sum_T e_T\lesssim\|f\|_2^2$ and every fixed envelope seminorm
of the grouped packet, after removal of the factor $r^{-(n-1)/2}$ and
the carrier, is bounded by $C e_T^{1/2}$.
Only frequency centers within $C/r$ of the input support are needed.

The following properties will be used at three different points
of the proof. The first allows induction on the radius, the second
allows comparison of averages, and the third estimates the energy
of packets meeting a graph at a given time.

\begin{proposition}\label{packets}
The packets $U_T$ satisfy the following estimates.
\begin{enumerate}
\item\label{packet-one}
For any selection $\cA$, put $e(\cA)=\sum_{T\in\cA}e_T$.
On $B$ its sum is
\begin{equation}\label{reexpand}
 \sum_{\nu\in\mathbb Z}e^{i\pi\nu v/(3R)} \propag(v)M_{\nu,\cA} \propag(t_0)f
       +O(R^{-100n^2}e(\cA)^{1/2}) .
\end{equation}
For each $\nu$, the datum $M_{\nu,\cA} \propag(t_0)f$ has norm at most
$C\br{\nu}^{-100n} e(\cA)^{1/2}$ and Fourier support
enlarged from the input by at most $C R^{-1/3}$. The operators
are linear for fixed selections, and $\br{\nu}^{100n}M_{\nu,\cA}$
satisfies \eqref{mask} with a uniform constant.
\item\label{packet-two}
On a cube $Q$ of side $r$, each selected sum has a Fourier series
of scalar modulations times exponential sums with space-time
frequencies $(\omega,h(\omega))$. After removal of each modulation,
the sum of squared coefficients is at most
\[
 C_N \br b^{-N} r^{-(n-1)}\sum_{T\in\cA:\ T\cap Q\ne\varnothing}e_T
\]
for modulation index $b\in\mathbb Z^n$ and every fixed $N$.
\item\label{packet-three}
Suppose the centers of the selected tubes at some common time
$|v|\le 2R$ lie within vertical distance $C_2r$ of
an allowed graph with height space $U$ and map $F$, $\lip F\le\kappa_0$. Then for $R\ge2$
\begin{equation}\label{plate}
 e(\cA)^{1/2}\lesssim_{C_2}
 \mathcal N_B(f)+R^{-100n}\|f\|_2 .
\end{equation}
In all cases
\begin{equation}\label{total}
 e(\cA)^{1/2}\lesssim R^{m/4}\mathcal N_B(f)+R^{-100n}\|f\|_2 .
\end{equation}
\end{enumerate}
\end{proposition}

\begin{proof}
Let $\varphi$ be the spatial partition function translated to $u$.
For a single term from $j$ to $u$, take the spatial Fourier
transform and remove $e^{iv h(\zeta)}$. With $w=r(\zeta-\omega)$
and $b=v/R$, what remains, apart from
$c_{\omega,j}r^{(n-1)/2}e^{-iu\cdot w}$ and a constant of
modulus one, is
\begin{align*}
 &e^{-ib R_\omega(w)}
    \cF_{Y\to w}\big[\varphi(Y) A_\omega(Y+u-j,b)\big],\\
 & R_\omega(w)=r^2\big(h(\omega+w/r)-h(\omega)
                              -\nabla h(\omega)\cdot w/r\big).
\end{align*}
Every fixed Schwartz seminorm in $w$, including after any fixed
number of $b$ derivatives, is $O_N((1+|u-j|)^{-N})$. Indeed
$R_\omega$ and its derivatives have uniform polynomial bounds
and the translated envelope is rapidly decreasing on the
fixed support of $\varphi$.

Truncate smoothly to $|w|\le2r^{1/3}$, keeping $|w|\le r^{1/3}$.
The discarded inverse transform in each tube is bounded by
$C_J r^{-J}e_T^{1/2}$ for every fixed $J$. There are
$O(r^{2(n-1)})$ tubes meeting $B$, so Cauchy--Schwarz gives
the error in \eqref{reexpand}. The retained profile vanishes
for $|b|\ge2$. Expand it in a Fourier series of period six
in $b$. Its coefficient of index $\nu$ has each fixed Schwartz
seminorm $O_N(\br\nu^{-N}(1+|u-j|)^{-N})$ in $w$.
Using the retained indices $(\omega,u)$ and summing the
resulting windows against the analysis coefficients defines
$M_{\nu,\cA}$ on all inputs. The selection may have been
found using particular data. We keep its indices fixed
in this operator.

After summation in $j$ divide each nonzero window by
$e_T^{1/2}\br\nu^{-100n}$. These normalized windows have
uniform rescaled Schwartz bounds. Their Gram entries decay
to arbitrary order in $|u-u'|+r|\omega-\omega'|$, by
Schwartz decay and integration by parts in $w$. This gives
the norm bound in part~\ref{packet-one}. For \eqref{mask}
test against an output frame atom before summing in $j$.
Use the coefficient estimate, then sum over $u-j$ and against
the input Gram matrix. This proves admissibility with a
constant independent of the selection.
Part~\ref{packet-two} follows by expanding the compact envelopes
on a fixed dilation of the rescaled cube with a smooth cutoff.
Only boundedly many tubes of a given frequency meet $Q$.

For part~\ref{packet-three} write
$c_{\omega,j}=\langle \propag(t_0+v)f,\propag(v)g^r_{rj,\omega}\rangle$.
Thus the analyzing windows are now the propagated atoms. They have summable off-diagonal
decay relative to the centers $rj-v\nabla h(\omega)$ in the same
frame coordinates. These shifted centers have bounded local
multiplicity in phase space, since $|v|\le 2r^2$ and $\nabla h$
is Lipschitz. Therefore
\[
 e(\cA)^{1/2}\lesssim_{C_2}
 \left\|\left(1+\frac{d_{U,F}(z)}{r}\right)^{-80}
      \one_{\{|z-z_0|\le 20R\}} \propag(t_0+v)f\right\|_2
     +C R^{-100n}\|f\|_2 .
\]
Indeed the centers for $u$ at the sampled time are within
$5R$ of $z_0$ for large $R$,
since the speeds are at most one. For $j$ use the extra factor
$(1+|j-u|)^{80}$ in the reciprocal graph weight.
For $|j-u|\ge r$ the defining convolution for $e_T^{1/2}$
has $\ell^1$ tail $O(R^{-100n})$. Otherwise the analyzing
centers stay within $6R$ of $z_0$. The spatial cube argument
of Lemma~\ref{scale} gives the weighted estimate there by
Schur, with rapid decay for the part of the input beyond $20R$.
This spatial comparison also holds for a scalar graph in
any vertical direction, and if the indicator is omitted the
tail term can be dropped. For this last assertion use the
weighted frame bound on the entire space, paying the polynomial
factor in $j-u$ and summing the full convolution. The restriction
on $\dim U$ enters only in the following step.

Increasing constants covers bounded radii. For an allowed graph
use an identity mask and one child of radius $R/2$ centered at $(z_0,t_0+v)$ in
\eqref{seminorm}. This proves \eqref{plate}. At $v=0$, partition
the centers by parallel spatial strips of width $r$ in the last
$m$ coordinates. There are $O(r^m)$ such strips and squaring and adding
gives \eqref{total}, taking a higher initial tail power if necessary.
\end{proof}

\section{Repeated concentration near graphs}\label{history}

There is a distinction between the graphs used in Section~\ref{propsec}
and the ones that occur at the borderline dimension in the partition
argument. The former have height spaces of dimension strictly
greater than $m/2$. Any two such spaces admit the pairing
\eqref{pair}. When the dimension is exactly $m/2$ we have to
retain some of the earlier height spaces to obtain this pairing.

When $m$ is odd the lists in this section are empty, so
$D_B(f)=\|f\|_2$ and $\energy(\cA)=e(\cA)$ below.
Suppose $m=2b$. A visit will be recorded for one family at
a time. We record a $b$-plane of heights, keeping all its
directions available for later use.

\subsection*{The choice of height spaces}
For two $b$-planes $U,U'\subset W_0$ put
\[
    \Gamma_i(U,U')=\|\pi_{U'}H_i|_U\|.
\]
Among any three such planes some pair has
$\Gamma_i(U,U')\ge c_*>0$. Indeed if every pair has zero
pairing, the last two planes both equal $(H_iU_1)^\perp$
in $W_0$ by invertibility. This common plane would be totally
isotropic for $H_i$, contradicting \eqref{noniso}.
Compactness gives $c_*$, uniformly over the finite families.
Use in Section~\ref{propsec} a lower bound for \eqref{pair} at most
$c_*$ and the minimum singular values of the $H_i$.
Thus the choices of $\epsilon_0,\kappa_0$ and the chart sizes
can be made before partitioning.

Call a plane a repeat for a family if its pairing with some
plane already recorded for that family is at least $c_*$.
Only a plane that is not a repeat may be added.
This permits at most $J_*=2k$ additions altogether.

\subsection*{The weighted norm}
A record is a list $(U,P,H,\mathcal S,(F_\tau)_{\tau\in\mathcal S})$.
Here $P$ is an earlier radius, $H\ge2$, and $\mathcal S$
is a nonempty list of times with spacing at least $c_*'P/H$,
with spatial graphs of height $U$ and Lipschitz constants
$\le\kappa_0$.
At a current ball $B$ of radius $R$ and central time $t_0$,
the record is used only if
\begin{equation}\label{sep-time}
          c_*'P/H\le|\tau-t|\le CP\qquad(|t-t_0|\le3R).
\end{equation}
The constant $c_*'>0$ may depend on earlier geometry.
The list thus has $O(H)$ entries.
Given all the records of this family and a scale $s$ with
$s\le\sqrt P$ for each of them, define
\begin{equation}\label{oneweight}
 \weight_s(z,\omega;t)=
 \left(1+\max_{\rm records}\frac{s}{P}\min_{\tau\in\mathcal S}
 d_{U,F_\tau}\big(z+(\tau-t)V_i(\omega)\big)\right)^{10}
\end{equation}
with empty maximum zero. Its ratio at two phase space points
at the same time is bounded by
\[
       C(1+|z-z'|/s+s|\omega-\omega'|)^{10}.
\]
Use $s^2\le P$, $|\tau-t|\lesssim P$ and the Lipschitz bounds.
Neither the minimum nor the maximum costs the size of the list.

Let $r=\sqrt R$, and let $w$ be the square root of the
immediately preceding radius, with $w=r$ initially.
We always have $r\le w\le\sqrt P$ for every record. Use
\[
 D_B(f)=\|\weight_w(\cdot\,;t_0)c_w(\propag_i(t_0)f)\|_{\ell^2},\qquad
 \energy(\cA)=\sum_{T\in\cA}\weight_r(ru,\omega;t_0)^2 e_T .
\]
The scale $w$ in $D_B$ is important. Replacing it by $r$
would lose the gain in Lemma~\ref{repeat}. These norms can
differ between families. All data used have finite incoming
norm, and $D_B(f)\ge\|f\|_2$. For several families we write
$\energy_i(\cA_i)$ and $e_i(\cA_i)$ for the weighted and
ordinary energies, respectively.

\begin{lemma}
We have
\begin{equation}\label{totbudget}
             \sum_T \weight_r(ru,\omega;t_0)^2 e_T
                        \lesssim D_B(f)^2 .
\end{equation}
Write $g_\nu=\propag_i(-t_0)\br{\nu}^{100n}M_{\nu,\cA}\propag_i(t_0)f$
as in \eqref{reexpand}. At a child $B'$ of radius $L\le R/2$
and central time $t'$ with $|t'-t_0|\le3R$, keep the records
and use incoming scale $r$. One may add a record with $P=R$
if every selected tube satisfies
\[
  \min_{\tau\in\mathcal S}
       d_{U,F_\tau}(ru+(\tau-t_0)V_i(\omega))\le C_2r .
\]
In either case
\begin{equation}\label{carry}
                    D_{B'}(g_\nu)\lesssim_{C_2} \energy(\cA)^{1/2}
\end{equation}
independently of $H$ and $R/L$.
\end{lemma}
\begin{proof}
At a fixed time we may decrease the frame scale from $s$ to
$l\le s$ at constant cost in the weighted norm. Group both
frames into blocks of spatial side $s$ and frequency side
$1/l$. As in Lemma~\ref{scale}, only neighboring frequency
blocks interact and the unweighted block norms decay rapidly
in the spatial block distance $d$. For any input and output
in such blocks,
\[
       \weight_l(z',\omega';t)
                \lesssim (1+d)^{10}\weight_s(z,\omega;t)
\]
since $ls\le P$ and $|\omega-\omega'|\lesssim1/l$.
Use the diagonal weights on every block, followed by Schur.
Pass from $w$ to $r$ and apply discrete Young to the defining
convolution for $e_T$, paying a factor $O((1+|j-u|)^{10})$
for moving the weight. This proves \eqref{totbudget}.

For \eqref{carry} the synthesized windows of \eqref{reexpand}
have coefficients bounded by $Ce_T^{1/2}$ after normalization.
At $t'$ their centers are $ru+(t'-t_0)V_i(\omega)$, with
uniform Schwartz bounds at scale $r$. Along these trajectories
the old weights are unchanged, and the new contribution inside
the maximum is at most $C_2$. The weight ratio bound and
Schur's test at scale $r$ finish the proof.
\end{proof}

\begin{lemma}\label{repeat}
Let a current graph of height $U'$ and slope $\le\kappa_0$ at
one time $|t-t_0|\le2R$ be a repeat for family $i$ by virtue
of a record with parameters $U,P,H$. For any selection of this
family with centers at time $t$ within vertical distance $C_2r$
of the graph,
\begin{equation}\label{repeated}
        e(\cA)^{1/2}\lesssim H(r/w)^\theta D_B(f) .
\end{equation}
Here $\theta$ is from Lemma~\ref{scale}. The constant may depend
on $C_2,c_*'$.
\end{lemma}
\begin{proof}
Choose unit $e\in U'$, $e'\in U$ satisfying \eqref{pair}.
Let $d_1$ be the scalar distance in direction $e$ at the current
graph. By the proof of \eqref{plate} without spatial truncation
it suffices to control
$\|(1+d_1/r)^{-80}\propag_i(t)f\|_2$.
At time $t$ the weighted $w$-frame norm is at most $C D_B(f)$
by propagation over $|t-t_0|\le 2w^2$ and the weight ratio
estimate, as in \eqref{carry}. For clarity, at these frequencies
the centers of the analyzing windows meeting the data are
within $O(1/w)$ of the enlarged chart, where the two choices
of velocity in Section~\ref{propsec} agree up to $O(1/w)$.

By duality take $h$ with $\|(1+d_1/r)^{80}h\|_2\le1$.
Parseval and Cauchy--Schwarz bound $|\langle \propag_i(t)f,h\rangle|$
by $C D_B(f)$ times
$\|\weight_w(\cdot\,;t)^{-1}c_w(h)\|_2$.
For each $\tau$ use the $e'$ component of $F_\tau$ as target
graph in Lemma~\ref{scale}, with $D=P$ and time difference
$\tau-t$. The corresponding scalar distance is at most the
full distance. The reciprocal of the weight in \eqref{oneweight}
is at most the maximum of the resulting negative factors at
scale $w$. The positive factors in $J_w$ are at least one,
while $J_r^{(\tau)}(h)\lesssim1$ by the spatial weighted
frame comparison of Lemma~\ref{sep}. With
$\Lambda_\tau=\max(1,P/|\tau-t|)$ we obtain
\[
 \|\weight_w^{-1}c_w(h)\|_2^2
    \le\sum_{\tau\in\mathcal S}J_w^{(\tau)}(h)^2
    \lesssim (r/w)^{2\theta}\sum_{\tau\in\mathcal S}\Lambda_\tau^2
    \lesssim H^2(r/w)^{2\theta}.
\]
Indeed by the spacing and \eqref{sep-time} the $j$th closest
sample has distance $\gtrsim jP/H$, and $j\lesssim H$.
This proves \eqref{repeated}.
\end{proof}

\section{Induction on a smaller ball}\label{childsec}
In the proof of Proposition~\ref{refine} impose a margin
$m_0-R^{-1/4}$ from the boundary of each extended chart for large
radii $R$, where $m_0$ is smaller than the initial margins.
For the child radii $L=R/K$, $K\ge2$ fixed before taking $R$ large,
the support enlargement $C R^{-1/3}$ is admissible. We use induction
only above a fixed large threshold, treating bounded scales by
Cauchy--Schwarz. More explicitly, start with a fixed lower radius
where the margin is positive, and take the induction threshold
large enough that all children are above that lower radius.
The margin difference $(K^{1/4}-1)R^{-1/4}$ eventually exceeds
the support increase for every fixed $K\ge2$. Let $C_{\rm ind}\ge1$ be the proposed constant in
\eqref{refined}. With selections $\cA_i$ on a child ball $B'$
whose center lies within $10R$, induction on $B'$ gives the following
upper bound for the integral of the selected product to power $p$
over $B\cap B'$
\begin{equation}\label{child}
 C C_{\rm ind}(L/R)^{\delta q} H_B(f_1)^q
       e_1(\cA_1)^{a-q/2}\prod_{i=2}^k e_i(\cA_i)^a .
\end{equation}
To see this, the normalized datum at time zero of the first wave
in the $\nu$th term of \eqref{reexpand} is
\[
       b_\nu=\propag_1(-t_0)\br\nu^{100n} M_{\nu,\cA_1} \propag_1(t_0)f_1 .
\]
We have both $\|b_\nu\|_2\lesssim e_1(\cA_1)^{1/2}$ and, by
\eqref{nest},
$\mathcal N_{B'}(b_\nu)\le C_1(L/R)^\delta\mathcal N_B(f_1)$.
These two estimates are used with exponents $p-q$ and $q$,
respectively. The extra term in $H_{B'}$ is bounded by
\[
 C L^{-20n}(R^{m/4}\mathcal N_B(f_1)+R^{-100n}\|f_1\|_2)
       \le C(L/R)^\delta H_B(f_1)
\]
for $R$ large depending on $K$ by \eqref{total}. Each time modulation
has modulus one, so the summation rule of Section~\ref{intro} sums the series with a fixed
constant. Terms with an error cost
$C R^{n-100n^2p}\prod e_i(\cA_i)^a$ by the uniform pointwise
bounds for the waves and the error estimate. This is absorbed by
\eqref{child} for $R$ large compared with the fixed $K$, since $e_1^{1/2}\lesssim\|f_1\|_2\le R^{20n}H_B(f_1)$.
The constant in \eqref{child} is independent of $K$. The threshold
on $R$ may depend on $K$. This distinction will allow us to
choose the ratio of the radii after the constants in the estimates
for the energies have been fixed.

Put $b_1=a-q/2$, $b_i=a$ for $i>1$. Define
\begin{equation}\label{budget}
       \mathcal B_B(f)=H_B(f_1)^q\prod_i D_B(f_i)^{2b_i}.
\end{equation}
A continuation to a new ball means that, instead of invoking
the inductive estimate immediately, we run the partition argument
again, with the records and incoming norms in Section~\ref{history}.
A bound by $C'\mathcal B_{B'}$ for the continued problems yields
the right side of \eqref{child} with $C'$ in place of $C_{\rm ind}$
and all $e_i$ replaced by $\energy_i$, by \eqref{carry}. The implicit
constant can depend on $C_2$ in \eqref{carry}.
In a continuation the center of the child has time distance at
most $3R$, as required there. The use of \eqref{total} in
the tail term concerns the ordinary energy and is unchanged.
We take $C'\ge1$ when using this convention. Otherwise absorb the
negligible error separately in the fixed terminal constant.

\section{Comparison of averages at two scales}\label{heatsec}

In the next section we will encounter products of exponential
sums whose frequencies are close to graphs of different
codimensions. The sum of these codimensions can be less than
$n$. Suppose that $d$ coordinates are left over. In passing from
averages on balls of radius $L$ to averages on balls of radius
$B$ we can afford the factor $(B/L)^{d\sigma}$. Any additional
power of $B/L$ would cause a loss at the endpoint.

We first prove an estimate for positive densities satisfying
approximate conservation laws. The observation which allows us
to obtain the precise exponent is that certain linear combinations
of a density and the components of its currents are positive.
We apply the heat equation to these combinations and use the
differences of their logarithmic gradients to control the variation
of the directions of propagation.

\subsection*{A heat inequality}
Let the $I_i\subset\{1,\dots,n\}$ be nonempty and pairwise
disjoint, leaving $d$ indices unused. Fix $r\ge1$.
Suppose $\rho_i>0$ and real vector fields $J_{ij}$, $j\in I_i$,
on $\R^n$ satisfy
\begin{equation}\label{current}
 |J_{ij}|\le\varepsilon \rho_i,\qquad
 |\partial_j\rho_i-\operatorname{div}J_{ij}|\le C r^{-1}\rho_i .
\end{equation}
We need only smooth densities with integrable polynomial tails
and with the derivatives of the densities and currents through
order three bounded by constants times the respective densities.
Evolve all of them by $\partial_s=\Delta$ starting at $s=0$,
and use the same notation at time $s$. Positivity preserves
\eqref{current} and the derivative bounds.

\begin{lemma}\label{intheat}
For sufficiently small $\varepsilon$ and $1\le L\le r$,
\begin{equation}\label{intbound}
 \int_{\R^n}\prod_i\rho_i(L^2,X)^a\dd X
 \lesssim (r/L)^{d\sigma} r^{-n\sigma}
                         \prod_i\|\rho_i(0)\|_1^a .
\end{equation}
This also holds after independent translations of the families.
\end{lemma}

\begin{proof}
Write $b=ka=1+\sigma$. Take $A$ large, then $\varepsilon$
small so $A\varepsilon<1/2$. For each $i$ let $\mathbb E_i$
be the uniform average over the $2n|I_i|$ positive heat solutions
\[
  u_{i,\ell}=\rho_i\pm A(J_{ij})_h,\qquad
       j\in I_i,\quad 1\le h\le n ,
\]
where $\ell$ includes the sign. These are comparable to $\rho_i$
and have mean $\rho_i$. Put
\begin{align*}
 F&=\exp\left(a\sum_i\mathbb E_i\log u_{i,\ell}\right),
 & Z_{i,\ell}&=\nabla\log u_{i,\ell},\\
 \bar Z_i&=\mathbb E_i Z_{i,\ell},&
 Z&=k^{-1}\sum_i\bar Z_i,\qquad
 S=\sum_i\mathbb E_i|Z_{i,\ell}-Z|^2 .
\end{align*}
Then $F\asymp\prod_i\rho_i^a$, $\nabla F=bF Z$ and
\begin{equation}\label{heatidentity}
    (\partial_s-\Delta) F=F(a S-b\sigma|Z|^2).
\end{equation}
This follows from $(\partial_s-\Delta)\log u=|\nabla\log u|^2$
for a positive heat solution.

Let $v_{ij}=J_{ij}/\rho_i$, $w_{ij}=e_j-v_{ij}$, and let $Q$
be the orthogonal projection onto the span of the $w_{ij}$.
Set $P=I-Q$. We claim, for any fixed small $\tau>0$,
\begin{equation}\label{var}
   |\nabla v_{ij}|\lesssim A^{-1}\sqrt S,\qquad
   |QZ|^2\le\left(\frac{k-1}{k}+\tau\right)S+C_\tau r^{-2}.
\end{equation}
For the first inequality, the difference of the two gradients
for opposite signs in component $h$ is
$2A\nabla (v_{ij})_h/(1-A^2(v_{ij})_h^2)$.
Also, $Z_i^0=\nabla\log\rho_i$ is the average of the
$Z_{i,\ell}$ with weights $u_{i,\ell}/\rho_i$, hence
$|Z_i^0-\bar Z_i|\lesssim A\varepsilon\sqrt S$.
By \eqref{current},
\[
 w_{ij}\cdot Z_i^0=\operatorname{div}v_{ij}+O(r^{-1}).
\]
Consequently $w_{ij}\cdot Z$ differs from
$e_j\cdot(Z-\bar Z_i)$ by
$O((A^{-1}+A\varepsilon)\sqrt S+r^{-1})$.
In a fixed coordinate the $k$ deviations $\bar Z_i-Z$
sum to zero, so the square of any one is at most $(k-1)/k$
times the sum of their squares in that coordinate. The indices
$j$ are distinct and $\sum_i|\bar Z_i-Z|^2\le S$. The Gram
matrix of the $w_{ij}$ is $I+O(\varepsilon)$. These facts give
\eqref{var} by choosing $A$ large and then $\varepsilon$ small.

The strict margin is
\[
 a-b\sigma(k-1)/k=a\big(1-(k-1)\sigma\big)
                          =\frac{am}{n+k-2}>0 .
\]
This is where we use $k<n$. For $k=n$ the margin is zero.
Thus, taking $\tau$ small first, the right side of
\eqref{heatidentity} is bounded below by
$F(cS-Cr^{-2})-b\sigma F|PZ|^2$ with $c>0$ independent of $A$.
Integrate the last term by parts, using $\nabla F=bFZ$,
to obtain
\[
 -b\sigma\int F|PZ|^2
   =\sigma\int F\big(P:\nabla Z+(\operatorname{div}P)\cdot Z\big).
\]
Here $P:\nabla Z=\operatorname{tr}(P\nabla Z)$.
For a positive heat solution $u$,
$\nabla^2\log u+I/(2s)$ is the covariance matrix of $Y$
divided by $4s^2$ for the probability law proportional to
$e^{-|X-Y|^2/(4s)}u(0,Y)\dd Y$. Averaging and using
$\operatorname{rank}P=d$ gives $P:\nabla Z\ge-d/(2s)$.

It is important to keep the coefficient of $d/(2s)$ unchanged.
An estimate of the error using the full $|Z|$ could change this
coefficient. To see how to avoid this, write $Q=\sum w\otimes w$ in the orthonormal
basis obtained from the $w_{ij}$ by Gram--Schmidt.
Each $|\nabla w|\lesssim A^{-1}\sqrt S$. The identity
\[
 \operatorname{div}\big((w\cdot\nabla)w-w\operatorname{div}w\big)
       =\operatorname{tr}((\nabla w)^2)-(\operatorname{div}w)^2
\]
cancels the second derivatives. Indeed it allows us in the
integral against $\nabla F$ to replace
$\operatorname{div}(w\otimes w)$ by $2w\operatorname{div}w$
with error at most $C\int F|\nabla w|^2$. More explicitly,
\begin{align*}
 &\int \nabla F\cdot
   \big(\operatorname{div}(w\otimes w)-2w\operatorname{div}w\big)\\
 &\qquad=-\int F\left(\operatorname{tr}((\nabla w)^2)
                              -(\operatorname{div}w)^2\right).
\end{align*}
Since $w\cdot Z=w\cdot QZ$, it follows that
\[
 \left|\int F(\operatorname{div}P)\cdot Z\right|
 \lesssim \int F\big(A^{-1}\sqrt S\,|QZ|+A^{-2}S\big)
 \lesssim A^{-1}\int F(S+C_\tau r^{-2}).
\]
All integrations follow by taking spatial cutoffs to infinity,
using the derivative bounds and integrability stipulated above.
Increasing $A$ and decreasing $\varepsilon$ if needed leaves
\[
  \left(\frac{\dd}{\dd s}+\frac{d\sigma}{2s}
                           +\frac{C}{r^2}\right)\int F\ge0 .
\]
Integrate from $L^2$ to $r^2$. At $r^2$ use H\"older with
$k$ equal exponents and the $L^1$ to $L^{ka}$ heat estimate
on each $\rho_i$. This yields \eqref{intbound}.
\end{proof}

\subsection*{Frequencies close to graphs}
Use the squared averages
\[
 K_{L,N}(X)=L^{-n}\br{X/L}^{-N},\qquad
 \rho_{L,N}[u]=K_{L,N}*|u|^2 .
\]
We allow uniformly conditioned linear changes of basis in
physical space with the dual changes in frequency. Balls
and the kernels in these averages are then comparable up to
fixed constants and fixed dilations.

In the coordinates complementary to $I_i$ use a cube of
side $\epsilon$ and a graph
\[
     \lambda_{I_i}=\Phi_i(\xi),\qquad
     \xi=\lambda_{I_i^c}.
\]
Assume $|\nabla\Phi_i|\lesssim\epsilon$ and uniform higher
derivative bounds on the concentric double cube. The small
constant $\epsilon$ will be chosen after the weight orders.

\begin{lemma}\label{avcompare}
Fix a sufficiently large even integer $N$. For a sufficiently
large even $N'$ depending only on $N,n,k$, let
$1\le L\le B$, and let $u_i$ be finite exponential sums with
frequencies satisfying the box condition and
$|\lambda_{I_i}-\Phi_i(\xi)|\le C_2/B$. Then
\begin{equation}\label{comparison}
 \int_{|X-X_0|\le B}\prod_i\rho_{L,N'}[u_i](X)^a\dd X
 \lesssim_{C_2} B^n (B/L)^{d\sigma}
                         \prod_i\rho_{B,N}[u_i](X_0)^a.
\end{equation}
No frequency separation is required. The dependence on $1+C_2$
is polynomial, and any larger input order $N'$ also works.
\end{lemma}

\begin{proof}
Discard the trivial case of an identically zero sum.
Translate to $X_0=0$ and put $r=B/(4(1+C_2))$.
If $L>r$ the pointwise kernel comparison with cost
$C(B/L)^n$ per average suffices, since $B/L\le4(1+C_2)$.
Suppose $L\le r$. We explain the construction for one family,
suppressing $i$ and writing $u=\sum_\lambda c_\lambda e^{iX\cdot\lambda}$.

Replacing a frequency by a nearby point on the graph could
destroy cancellation in the right hand side of \eqref{comparison}.
We keep the original frequencies and form the vector $U=(u_\alpha)$,
indexed by multi-indices in the assigned coordinates, with
\[
 d(\lambda)=r(\lambda_I-\Phi(\xi)),\qquad
 u_\alpha(X)=\sum_\lambda d(\lambda)^\alpha c_\lambda
                                       e^{iX\cdot\lambda}.
\]
Its zeroth component is $u$, and $|d(\lambda)|\le1/4$, with the thickness in the hypothesis
measured in Euclidean norm.
Multiplying each coefficient by $d_j(\lambda)$ just shifts
$\alpha$ to $\alpha+e_j$, a contraction on the sequence space.
The vector also satisfies
\begin{equation}\label{corr}
 \int \br{X/B}^{-N}|U(X)|^2\dd X
            \lesssim \int \br{X/B}^{-N}|u(X)|^2\dd X .
\end{equation}
Indeed insert smooth cutoffs to the enlarged base box and
$|d|\le1/2$ equal to one on the given frequencies. The symbol
$d^\alpha$ times these cutoffs has derivatives of order $h\le N/2$
bounded by $C_N(3/4)^{|\alpha|}B^h$. Its multiplier has norm
$O_N((3/4)^{|\alpha|})$ on $L^2(\br{X/B}^{N}\dd X)$, by Plancherel
and commuting the monomials in $X/B$ of degrees at most $N/2$
through the multiplier. Apply the same argument to the adjoint
and dualize for the negative weight. This applies to the finite
sums by distributional Fourier inversion or approximation in
the weighted space. Sum the squared bounds to get \eqref{corr}.

Let $K$ be a product of probability kernels
$C_M\epsilon\br{\epsilon x}^{-2M}$ with $2M>N+2n$.
Put $\rho=K*|U|^2$. For $j\in I$ define $J_j$ by inserting
the vector
\[
 c_j(\xi,\xi')=\int_0^1\nabla\Phi_j(\xi'+v(\xi-\xi'))\dd v
\]
with zeros in $I$ into the double sum for $|U|^2$, then convolving
with $K$ and taking real parts. The mean value formula and the
shift just described give
\[
 |\partial_j\rho-\operatorname{div}J_j|
       \le 2r^{-1}\rho,\qquad |J_j|\lesssim\epsilon\rho .
\]
In detail, after subtracting the graph difference the derivative
in the double sum inserts $i(d_j(\lambda)-d_j(\lambda'))/r$.
The two terms are inner products of $U$ with its shift.
For the current bound expand $c_j$ with a cutoff to the enlarged
box in both base variables, at scale $\epsilon$. The Fourier
coefficients are $O_H(\epsilon\br{\ell,\ell'}^{-H})$ to every
fixed order, since each positive order derivative after rescaling
gains at least one $\epsilon$. The series translates the two
copies of $U$ by $O((|\ell|+|\ell'|)/\epsilon)$. Cauchy--Schwarz
and the polynomial ratio bound for the translated kernels give
the assertion. Derivatives on $K$ give the required derivative
bounds as well.

Multiply $\rho,J_j$ by $\br{X/B}^{-N}$, and denote these initial
data for heat evolution by $\rho_i(0),J_{ij}(0)$. The product rule
costs $O(1/B)$ relative to the density, so \eqref{current} holds
for small enough $\epsilon$. By convolution and \eqref{corr},
\[
             \|\rho_i(0)\|_1\lesssim B^n\rho_{B,N}[u_i](0).
\]
After modulation the frequencies are in a fixed bounded box
when $L\le r$. Take a Schwartz reproducing kernel $\psi$ for
that box. Cauchy--Schwarz gives
$|u_i|^2\le(\int|\psi|^2/K) K*|u_i|^2$ with a constant
allowed to depend on $\epsilon$.
For $|X|\le B$, divide the convolution at scale $L$ into cubes
of side $L$ centered at $X+Lh$. On each cube the heat kernel
centered there at time $L^2$ is $\gtrsim L^{-n}$ and removing
the initial weight costs $O(\br h^N)$. Hence
\[
   \rho_{L,N'}[u_i](X)\lesssim
     \sum_{h\in\mathbb Z^n}\br h^{-N'+N}\rho_i(L^2,X+Lh).
\]
Use subadditivity since $a<1$, and apply Lemma~\ref{intheat} for
each tuple of translations. The sums converge for $N'>N+2n/a$.
The resulting factor is
$B^{nka}r^{-n\sigma}(r/L)^{d\sigma}$, which proves
\eqref{comparison} with polynomial dependence as asserted.
\end{proof}

\subsection*{Using a different graph at each scale}
Let $1=L_0\le L_1\le\cdots\le L_v=r$ be a fixed finite
list of scales. Suppose for the step from $L_i$ to $L_{i+1}$
the graph hypotheses of Lemma~\ref{avcompare} hold with
coordinate thickness $C_2/L_{i+1}$ and $d_i$ unused coordinates.
Then on any cube $Q$ of side $r$ and center $X_Q$,
\begin{equation}\label{chain}
  \int_Q\prod_t|u_t|^p \lesssim_{C_2,v}
      r^n\prod_{i=0}^{v-1}(L_{i+1}/L_i)^{d_i\sigma}
                   \prod_t\rho_{r,N_*}[u_t](X_Q)^a .
\end{equation}
Here $N_*$ can be any fixed large even exponent. The constant
in the comparison is polynomial in $1+C_2$ for fixed $v$.
To see this, start with
reproduction at scale one using the bounded frequency sets.
For each step cover the current region by balls of radius
$L_{i+1}$ with bounded overlap. The right side of
\eqref{comparison} on each ball is bounded by its scale
factor times the integral of the new product of averages
there, by comparability of the weights under bounded shifts
in scale units. The region enlarges by at most $C L_{i+1}$.
For the last step use comparability on the resulting fixed
enlargement of $Q$. Choose the weight exponents backwards,
starting from $N_*$. The number of steps will be bounded
in terms of dimension. No compatibility between the bases
or graphs of successive steps is required.

\section{An estimate for wave packets subject to angular restrictions}\label{anglesec}

Recall that $m=n-k$, $r=\sqrt R$ and $\sigma=2/(n+k-2)$.
For an integer $0\le j\le m/2$ put
\[
     h=m-j,\qquad
     \lambda_j=1-(k+j-1)\sigma
                =\frac{m-2j}{n+k-2}.
\]
In this section $j$ counts the directions still available
after $h$ constraints have been imposed on just one family.
The following estimate will be applied to cubes near a set of
dimension $k+j$ when all families are nearly tangent to it.
The hypothesis is formulated for one family in order to allow
the other families to meet the set transversally.

\begin{proposition}\label{wall}
Consider a list of distinct cubes $Q$ of side $r$ from a
single grid, meeting $B_R$. In each cube allow arbitrary
selections $\cA_i(Q)$ of the packets of Section~\ref{packsec}
incident to the cube. Write $N_T$ for the unit direction
of $T$, oriented to have positive time component. Suppose that for some family $i_0$
and some $h$-dimensional subspace $U_Q$ close to a subspace
of $W_0$, all its selected packets satisfy
\begin{equation}\label{narrow}
               |\pi_{U_Q}N_T|\le C_2/r .
\end{equation}
Both the family and the subspace may vary with the cube.
Let $\energy_i^0$ be the sum of the energies $e_T$ of the distinct
tubes used from family $i$. If each tube in family one is
used on at most $C_3 r/H$ cubes, $H\ge1$, then
\begin{equation}\label{inc}
 \sum_Q\int_Q\prod_i\left|\sum_{T\in\cA_i(Q)}U_{i,T}\right|^p
       \lesssim_{C_2,C_3} H^{-\lambda_j/k}\prod_i(\energy_i^0)^a .
\end{equation}
The same estimate holds with any one family distinguished.
With $H=1$ the length hypothesis is automatic for a fixed
$C_3$ depending on the packet geometry. Dependence
on $1+C_2$ is polynomial. Only \eqref{trans} and \eqref{invert}
are used.
\end{proposition}

\subsection*{From direction constraints to frequency graphs}
Let $U$ be any $l$-plane sufficiently close to a subspace
of $W_0$, with $1\le l\le m$. The condition on family $i$
\[
                      |\pi_U N_i(\zeta)|\le C_2/L
\]
places the frequency $\zeta$ within $C C_2/L$ in the assigned coordinates of a smooth
submanifold of codimension $l+1$ in ambient frequency space.
Moreover, the submanifold and the other $k-1$ original
hypersurfaces satisfy the graph hypotheses of Section~\ref{heatsec}
with $d=m-l$ omitted coordinates.

Indeed, let $w_1,\ldots,w_l$ be an orthonormal basis of a
nearby reference $l$-plane in $W_0$. At the reference tuple,
the tangential gradients on $S_i$ of
$\langle N_i,w_b\rangle$ are $-A_i w_b$. The projections of
these vectors on $W_0$ are uniformly independent by
\eqref{invert}. Thus the $n_i$ together with the $A_i w_b$
form a uniformly independent system. Complete it to a basis
in physical space and assign the $l$ extra coordinates to
family $i$. If $M$ has the basis vectors as columns,
the new frequencies are $M^t\zeta$ and their normals transform
by $M^{-1}$. At the reference tuple the new normal spaces
are therefore the required coordinate spaces. The implicit function theorem,
with $U$ as a parameter, gives the assertion on small charts
with fixed margins. The slope can be made as small as required
in Section~\ref{heatsec} and higher derivatives are uniformly
bounded. This is uniform by compactness of the relevant
Grassmannians. Choose the chart sizes and plane tolerance so that the
solutions of the zero equations at the central base
coordinates are well inside the graph boxes. Indeed by the
parameter version of the implicit function theorem the
corresponding graphs persist for all these planes, on a
single smaller box, with bounded inverse differential
in the solved variables. The distance estimate follows
from this inverse bound applied between the observed and
zero levels. The smallness choices are independent of $C_2$.
In the heat comparisons choose all weight orders backwards
through at most $1+\lfloor m/2\rfloor$ steps first, then
the slope threshold, then the plane and chart tolerances.

\subsection*{A local estimate from a sequence of subspaces}
Fix one cube. Let $m_i(Q)=\sum_{T\in\cA_i(Q)}e_T$, abbreviated
as $m_i$. Denote the integral in the cube by $\mu(Q)$.
Suppose, in addition to \eqref{narrow}, that for some index
$i$ there are planes $P_0,\ldots,P_{j-1}$ of dimensions
$k,\ldots,k+j-1$, with $P_v^\perp$ close to subspaces of
$W_0$, and numbers
\[
                 1\ge\alpha_1\ge\cdots\ge\alpha_j\ge1/r
\]
such that the family $i$ directions satisfy
\begin{equation}\label{flagcond}
       |\pi_{P_{v-1}^\perp}N_T|\le C_4\alpha_v
                         \quad (1\le v\le j).
\end{equation}
We allow $i=i_0$. We claim
\begin{equation}\label{flaglocal}
       \mu(Q)\lesssim r^{-\lambda_j}
                    (\alpha_1\cdots\alpha_j)^\sigma
                               \prod_i m_i^a .
\end{equation}
The empty product convention is used for $j=0$.

Indeed, expand the packets on $Q$ by part~\ref{packet-two} of Proposition~\ref{packets}
and remove the scalar modulations. Use \eqref{chain} on each
resulting product of exponential sums. The modulations are common
to all the summands of a given Fourier series coefficient and
disappear on taking absolute values. The consecutive scales are
\[
                 1,\ \alpha_1^{-1},\ldots,\alpha_j^{-1},\ r .
\]
At the step ending at $\alpha_v^{-1}$ use \eqref{flagcond}
and the graph construction above with $l=m-v+1$. This leaves
$d=v-1$ unused coordinates. At the last step \eqref{narrow}
leaves $d=j$. These last constraints may be on a different family and
need not be nested with the earlier ones. The factors multiply to
\[
      \left(\prod_{v=1}^j
          (\alpha_{v-1}/\alpha_v)^{(v-1)\sigma}\right)
                      (r\alpha_j)^{j\sigma}
       = r^{j\sigma}(\alpha_1\cdots\alpha_j)^\sigma ,
       \qquad \alpha_0=1.
\]
For $j=0$ there is just one step with $d=0$.
The carrier frequencies are $1/r$-separated after grouping
equal centers. The final weighted squared averages are at
most $C_N\br b^{-N} r^{-(n-1)}m_i$ for each modulation
index $b$. This follows from part~\ref{packet-two} of Proposition~\ref{packets} by
summable Gram rows, since the Fourier transform of the
smooth integrable weight decays rapidly in scale units.
Sum the rapidly decaying modulation series by the convention
of Section~\ref{intro}. This proves \eqref{flaglocal} since
\[
       n-ka(n-1)+j\sigma=-m\sigma/2+j\sigma=-\lambda_j .
\]
The constants have polynomial dependence on the two thickness
parameters.

\subsection*{Determinant averages and the choice of planes}
Discard cubes with zero energy in any family. Suppose $j\ge1$. At the cube sample $N_1,\ldots,N_k$
independently with probabilities $e_T/m_i$ in their respective
families. For each $i$ take $j$ additional independent samples
from family $i$ and perturb each by adding an independent
random vector uniform on
$\{\pm e_b/(2r): 1\le b\le n\}$, using a fixed orthonormal
basis of $\R^n$. Denote the perturbed vectors by
$\widetilde N_{i,1},\ldots,\widetilde N_{i,j}$, without
renormalizing, and let
\begin{equation}\label{averaged}
    D_i(Q)=\mathbb E\,|N_1\wedge\cdots\wedge N_k
        \wedge \widetilde N_{i,1}\wedge\cdots\wedge\widetilde N_{i,j}|.
\end{equation}
We will prove
\begin{equation}\label{multdet}
      \mu(Q)\lesssim r^{-\lambda_j}
                  \prod_{i=1}^k\big(D_i(Q)^{\sigma/k}m_i^a\big).
\end{equation}

In \eqref{averaged}, for each $i$ separately freeze a tuple of the first $k$
normals by averaging so the conditional expectation is at
most $D_i(Q)$. Its span $P_0$ is close to $V_0$ and the
wedge of the frozen tuple has magnitude $\gtrsim1$.
Write $V=P_0^\perp$ and let $v$ be the projection to $V$ of
a perturbed sample from family $i$. With independent copies,
\[
        \mathbb E |v_1\wedge\cdots\wedge v_j|\lesssim D_i(Q).
\]
Choose unit vectors $u_1,\ldots,u_j$ in $V$ successively by
maximizing $\mathbb E|u\cdot v|$ over the unit sphere orthogonal
to the preceding choices in $V$. Denote the maxima by
$\delta_1\ge\cdots\ge\delta_j$. They lie between $c_n/r$ and
$2$. In fact, averaging over the signs gives a lower bound
$\sum_b |u\cdot e_b|/(2nr)\ge1/(2nr)$ for every unit $u\in V$.
We have
\begin{equation}\label{widths}
                   \prod_{\ell=1}^j\delta_\ell\lesssim D_i(Q).
\end{equation}
To check this, define $b_\ell=\mathbb E[
  \operatorname{sgn}(u_\ell\cdot v)v]$. Its projection
orthogonal to the preceding choices has norm at most
$\delta_\ell$, by the maximizing property and duality, and
inner product $\delta_\ell$ with $u_\ell$. That projection is
therefore $\delta_\ell u_\ell$. The wedge of the $b_\ell$
has norm $\prod_\ell\delta_\ell$. By independence it is the
expectation of the wedge of the independent copies, multiplied
by signs. The triangle inequality proves \eqref{widths}.

Set $P_{\ell-1}=P_0+\spn(u_1,\ldots,u_{\ell-1})$.
The unperturbed sample below is a fresh random draw from
the original distribution of family $i$. Removing the perturbation
can only decrease each mean absolute scalar projection by Jensen's
inequality.
Summing over an orthonormal basis of $P_{\ell-1}^\perp$ gives
\[
       \mathbb E|\pi_{P_{\ell-1}^\perp}N_i|
                    \le n\delta_\ell .
\]
The planes and widths used here may depend on $i$. Split the
original tubes of family $i$ into dyadic classes according to
\[
        \max\left(1,\max_{1\le\ell\le j}
              |\pi_{P_{\ell-1}^\perp}N_T|/\delta_\ell\right)
                              \asymp 2^{b_i},\qquad b_i\ge0 .
\]
Their energies are at most $C 2^{-b_i}m_i$, by the first
moment bounds. In class $b_i$ one may take
$\alpha_\ell=\min(1,C_n 2^{b_i}\delta_\ell)$ in
\eqref{flagcond} with a fixed thickness constant, and their
product is at most $C 2^{jb_i}D_i(Q)$.

Split \emph{all} families this way before summing any of them.
On a fixed combination the estimate \eqref{flaglocal} is
available separately for each choice of $i$, since
\eqref{narrow} is inherited by subsets. Taking the geometric
mean of these $k$ bounds gives
\[
   C r^{-\lambda_j}\prod_i
    \left[D_i(Q)^{\sigma/k}m_i^a
               2^{-b_i(a-j\sigma/k)}\right] .
\]
Now $a-j\sigma/k=(n+k-2j)/(k(n+k-2))\ge\sigma>0$.
The summation convention of Section~\ref{intro} gives \eqref{multdet}.
Charging all $j$
large widths to the energy of a single family instead would
require $a>j\sigma$, which need not hold.

\subsection*{The sum over cubes}
We use the following form of the endpoint multilinear Kakeya
estimate. By an infinite $b$-tube we mean the $b$-neighborhood
of an affine line. The result for $n$ transverse families is
due to Guth \cite{GuthK}. We need the form with the wedge
inside the sum since some of the families will be repeated.

\begin{theorem}[Carbery and Valdimarsson {\cite[Theorem~1]{CV}}]
\label{Kakeya}
Let $2\le l\le n$, and let $\T_1,\ldots,\T_l$ be finite
families of infinite $1$-tubes in $\R^n$. Write $v_T$ for a
unit vector along the axis of $T$ and let $a_T\ge0$. Then
\begin{align*}
 &\int_{\R^n}\left(\sum_{T_1\in\T_1,\ldots,T_l\in\T_l}
        |v_{T_1}\wedge\cdots\wedge v_{T_l}|
        \prod_{i=1}^l a_{T_i}\one_{T_i}(X)\right)^{1/(l-1)}
                                                      \dd X\\
 &\hspace{40mm}\le C_{n,l}\prod_{i=1}^l
                       \left(\sum_{T\in\T_i}a_T\right)^{1/(l-1)}.
\end{align*}
\end{theorem}

For each $i$ we apply Theorem~\ref{Kakeya} with $l=k+j$.
We claim that
\begin{equation}\label{detcount}
  \sum_Q\left(D_i(Q)m_i(Q)^j\prod_{t=1}^k m_t(Q)\right)^{1/(k+j-1)}
       \lesssim\left((\energy_i^0)^j\prod_t \energy_t^0\right)^{1/(k+j-1)}.
\end{equation}
Indeed, expanding the expectation, $D_i m_i^j\prod_t m_t$
is the sum of the absolute wedges times the products of the
weights of the $k+j$ entries. The wedge stays inside this sum
since the repeated directions can be close. Use the original $k$
lists and $j$ additional copies of family
$i$, dividing each energy equally among its $2n$ perturbations
and absorbing the bounded norms of the perturbed vectors into
their weights. Each new line passes through the midpoint of the
original tube. An angular change $O(1/r)$ over length $O(R)$
costs $O(r)$ in width. Thus after an absolute enlargement
the infinite tubes cover all original cubes they were used
on. Remove all selections by positivity, dilate by $1/r$
and integrate on the resulting unit cubes. The argument
allows repetitions. For $j=0$ take $D_i=1$ and use the same
inequality for $k$ lists with \eqref{trans}. In that case
\eqref{multdet} is just \eqref{flaglocal}.

Put $\theta_j=(k+j-1)\sigma=1-\lambda_j$. The expression on the
right of \eqref{multdet}, apart from the constant and
$r^{-\lambda_j}$, is precisely
\[
 \prod_i\left[
   \left(D_i(Q)m_i(Q)^j\prod_t m_t(Q)\right)^{1/(k+j-1)}
        \right]^{\theta_j/k}
       \left(\prod_i m_i(Q)^{1/k}\right)^{\lambda_j}.
\]
In fact the energy exponent in any family is
$((k+j)\sigma+\lambda_j)/k=a$.
The last factor before raising to $\lambda_j$ has sum at most
$C C_3^{1/k} r H^{-1/k}\prod_i(\energy_i^0)^{1/k}$ by length and
H\"older. Apply H\"older to the displayed product and use
\eqref{detcount}. The powers of $r$ cancel. This proves
Proposition~\ref{wall}, including the case $\lambda_j=0$
where the last factor is omitted.

\begin{remark}
The point of the restriction $j\le m/2$ is exactly
$\theta_j\le1$. For larger $j$ the cell inequality below will
be strictly favorable. At $j=m/2$ there is no gain from the
length of the intersection, which is the reason for the
different treatment of this case in the refined estimate.
\end{remark}

\section{Partitioning and the terminal estimate}\label{part}

We use polynomial partitioning on planes. At a dimension drop
we lift the new zero set to a Lipschitz graph. This allows
singular sets and avoids any transversality requirement on
the polynomials. We first give the geometric facts we need.

\subsection*{Two facts about semialgebraic sets}
Bounded complexity means that the number and degrees of the
polynomials in a description by Boolean operations are bounded.
We use semialgebraic cell decomposition, choice and
quantifier elimination, uniformly for families of bounded complexity
\cite{BCR}.
For example, a choice from a nonempty fibre can be made by taking
an available cell and choosing successive coordinates on its
graphs or inside its intervals. We measure angles by
$\ang(v,T)=|\pi_{T^\perp}v|$ for unit $v$.

\begin{lemma}\label{geofact}
Let $Y$ be semialgebraic of bounded complexity and of dimension
at most $s$.
\begin{enumerate}
\item Given any small $\gamma>0$, there is a bounded decomposition
into sets $Z$ contained in $s'$-dimensional $C^1$ strata
of $Y$, $s'\le s$. Write $T_z$ for the tangent plane of the
parent stratum. For each piece there is an $s'$-plane $V$ for
which the projections onto $T_z$ and $V$ differ by at most
$\gamma$. The piece is contained in a graph over $V$ of
Lipschitz constant $C_n\gamma$. More generally, if
$\|\pi_U|_V\|\le\gamma'$ for a subspace $U$, with
$\gamma+\gamma'$ small, then it lies on a graph with height
$U$ of Lipschitz constant at most $C_n(\gamma+\gamma')$.
The graphs can be defined everywhere and chosen semialgebraic.
\item If $\ell(t)=x+tv$ is a unit speed line, the points $z\in Z$
within distance $b$ of the line with
$\ang(v,T_z)>\alpha$, $0<\alpha<1$, can be covered by a bounded
number of balls of radius $C b/\alpha$.
\end{enumerate}
The complexity and the number of pieces may depend on $\gamma$
and the incoming complexity. In part 2 the bounds are independent
of $b,\alpha$.
\end{lemma}

\begin{proof}
Stratify, then divide by a finite net of tangent planes. Each
resulting semialgebraic set is a bounded union of subsets in
which two points can be joined by a path of length at most a
dimensional constant times their distance. Indeed use the uniform
$L$-regular cell decomposition of Kurdyka and Parusi\'nski
\cite[Proposition~1.4]{KP} in the form stated in
\cite[Theorem~2.14]{PR}, with
the polynomial coefficients as parameters. Its cells, after
orthogonal changes, have this path property by induction. A graph
lifts a base path with bounded length distortion. In an open strip
above the path, clamp the linear interpolation of the endpoint
heights to the interval of permitted heights, moving the finite
bounds slightly inwards to stay inside. The variation incurred
is bounded by the variation of the two bounding functions plus
the height difference, using their derivative bounds. A compact
base path permits this inward adjustment. This proves the property
also for unbounded strips by omitting absent bounds.

Along the path the $U$ component of the velocity is at most
$(\gamma+\gamma')$ times the speed. Thus the same chord estimate
holds with a dimensional factor. Absorb the small vertical term
to obtain a graph over $U^\perp$. Taking $U=V^\perp$ gives the
first graph. Extend each height component by the Lipschitz
infimum formula. Quantifier elimination gives the asserted
complexity, including for these extensions.

For part 2, consider the $t$ for which a witness
$z\in Z$ with $|z-\ell(t)|\le b$ and the indicated angle exists.
Choose a semialgebraic witness $z(t)$ and subdivide the parameter
set into points and intervals where it is $C^1$ and every
component of $z(t)-\ell(t)$ is monotone. The number is uniform
by one-dimensional semialgebraic decomposition with parameters.
On each interval
\[
    |z'(t)-v|\ge\ang(v,T_{z(t)})>\alpha,\qquad
            \int |z'(t)-v|\dd t\le 2nb .
\]
Its length is at most $2nb/\alpha$. Every witness for its times
is within $b$ of the same line segment. This proves the covering.
\end{proof}

\subsection*{The dimension descent}
At the current radius $R$ we use one decomposition into packets
throughout the descent. Write $r=\sqrt R$, $b=\lambda r$ for a
sufficiently large fixed $\lambda$. At each stage we have a region
in the ball $B$ within $b$ of a bounded-complexity set. Initially
the set is $\R^n$. We may retain a fixed fraction of the mass
on a part with witnesses in one piece $Z$ of Lemma~\ref{geofact}.
Write $s$ for its stratum dimension and $V$ for its plane.
Choose witnesses measurably. At $s=0$ only boundedly many
balls of radius $O(b)$ are needed. The letter $z$ in $T_z$ refers
to a point of the set in space-time. In writing a graph in
space-time coordinates $(z,t)$ below, $z$ denotes just the
spatial variable.

More precisely the starting mass $M_0$ can be any nonnegative
density integrated over the region, dominated by the original
product to power $p$. If a selected product is split into a
fixed finite sum of products we can assign each point to a
largest summand and retain one part of positive relative mass.
On it the starting density remains bounded by a fixed multiple
of the chosen product to power $p$. Cuts below always decrease
$s$. We use $C_{\rm old}$ for constants allowed to depend on all
earlier fixed choices, including reciprocal fractions, lengths of
finite lists and $\lambda$, but independent of the next large
degree or radius ratio.

Call family $i$ near if $\ang(n_i,V)\le4\gamma$, and far otherwise.
Take the chart diameters small relative to $\gamma$. Thus every
far tube has angle $>2\gamma$ from $T_z$ on this piece.
Write $t_f$ for the number of far families. If $k-t_f>s$,
the projections of the near central normals onto $V$ would be
linearly dependent. Expanding their wedge after projection
would then give $|n_1\wedge\cdots\wedge n_k|\lesssim_n\gamma$,
contrary to \eqref{trans}. Thus $s+t_f\ge k$. The classification is made anew at
each dimension. Put $j=s+t_f-k$.

\subsection*{The cell estimate}
For $s\ge1$ project the current density onto $V$. The projection
is absolutely continuous. As in \cite{GuthP}, for a parameter
$D\ge2$ we may split it into $\asymp D^s$ sign sets of equal
mass by polynomials of total degree $O_n(D)$. Indeed at step $h$
bisect $2^h$ measures simultaneously by a polynomial of degree
$O_s(2^{h/s})$. On the unit sphere of coefficients the signed
mass differences are continuous and odd since nonzero polynomials
have null zero sets. Apply Borsuk--Ulam and sum the degrees up to
$2^h\asymp D^s$.

Write $\Sigma\subset V$ for the union of the zero sets. If at
least half the mass has projection within $b$ of $\Sigma$, write
the graph containing $Z$ as $v\mapsto v+G(v)$. The original
points in this part are within $5b$ of
$\{v+G(v):v\in\Sigma\}$, since the projected witnesses are
within $2b$ of $\Sigma$. Continue there with the enlarged
thickness. The dimension is at most $s-1$, and the new complexity
may depend on $D$.

Otherwise at least $cD^s$ sign sets trimmed by this neighborhood
have mass at least $c_{\rm old}D^{-s}M_0$ each. Indeed, each sign set has at most
$C D^{-s}$ times the current mass before trimming, and at least
half the total mass remains. A tube meets $O(D)$ such sets since
the axis has the same signs as a meeting
point and a line has $O(D)$ sign intervals. We take $b$ more
than ten times the packet radius. If the axis is in a zero set
it cannot give a trimmed meeting. A far tube meets only
$O_{\rm old}(1)$ trimmed sets. In fact apply Lemma~\ref{geofact}
to its axis at angle $2\gamma$ and distance $O(b)$, and use
the separation $2b$ of distinct trimmed sign sets. Averaging
over the substantial sign sets gives one with incident energies
for all $i$ bounded by
\begin{equation}\label{cell}
    C_{\rm old}D^{1-s-\epsilon_i}D_B(f_i)^2,\qquad
                     \epsilon_i=\one_{\{i\ {\rm far}\}} .
\end{equation}
To spell out the averaging, if $M_i(O)$ is the sum of the
energies of tubes meeting the portion in the trimmed sign set
$O$, then
\[
          \sum_O M_i(O)\lesssim_{\rm old}
                         D^{1-\epsilon_i}D_B(f_i)^2 .
\]
For a sufficiently large constant in \eqref{cell}, fewer than
$1/(2k)$ of the substantial sign sets violate that estimate for
a given $i$. This works for either ordinary or weighted energies
by Section~\ref{history}. All constants here are independent of $D$.

Cover the chosen part by boundedly many balls of radius $R/2$.
Applying \eqref{child} and paying for the reciprocal mass fraction
gives a coefficient of $C_{\rm ind}\mathcal B_B$ at most
\begin{equation}\label{degree}
            C_{\rm old} D^{s-\sum_i b_i(s-1+\epsilon_i)} .
\end{equation}
At $q=0$ the exponent equals
\begin{equation}\label{exponent}
    s-ka(s-1)-a t_f
          =\frac{m-2j}{n+k-2}-(a-\sigma)t_f,\qquad
              a-\sigma=\frac{m}{k(n+k-2)}>0.
\end{equation}
For $t_f=0$ and $2j\le m$ the first term on the right of
\eqref{exponent} is just $\lambda_j$ in Proposition~\ref{wall}.
Thus the gain from a short intersection is available precisely
when this term is positive. For $q>0$ the exponent of $D$ in
\eqref{degree} increases by at most $nq/2$. Every strictly
negative value at zero is at most $-1/(k(n+k-2))$,
so $q\le q_0$ leaves at least half the gap. Thus we
use this cell estimate when $j>m/2$, and also when $j=m/2$
and $t_f>0$. For $q$ sufficiently small these exponents are
uniformly negative, giving an arbitrarily small coefficient.
The only equality case in this range is
\begin{equation}\label{border}
        m\ {\rm even},\qquad s=k+m/2,\qquad t_f=0 .
\end{equation}
Here we will use the same partition with a different treatment
of its cells in Section~\ref{bordersec}.

For example, if $k=n-1$, the only remaining value of $j$ is zero
and $\lambda_0=1/(2n-3)$. For $k=n-2$ we also have to deal with
$j=1$ and $t_f=0$. This is the first occurrence of
\eqref{border}.

\subsection*{Graphs and times of contact}
When $0\le j\le m/2$ put $h=m-j$. Take an $h$-plane inside
\[
       \left(V+\spn\{n_i:i\text{ is far}\}\right)^\perp .
\]
This is possible by dimension. Each unit vector $e$ in
this plane has $|e\cdot n_i|\le4\gamma$ for all $i$.
By \eqref{trans}, $|\pi_{V_0}e|\le C_\nu\gamma$.
Consequently projection onto $W_0$ is injective there and
gives an $h$-plane $U$ at distance $O_\nu(\gamma)$ from it. Lemma~\ref{geofact} places
$Z$ on a graph
\begin{equation}\label{graphs}
  \pi_U z=F(\pi_{U^\perp}z,t),\qquad \lip F\le\kappa_0 ,
\end{equation}
where the orthogonal complement in the argument of $F$ is spatial.
Here and below $\gamma$ is chosen sufficiently small for this
and the plane tolerances in Section~\ref{anglesec}.

Write $z_T(t)=ru+(t-t_0)V_i(\omega)$ for the axis of a tube.
Use the closed set of times
\[
 I_T=\{t: |t-t_0|\le2R,\quad
     |\pi_U z_T(t)-F(\pi_{U^\perp}z_T(t),t)|\le C_5r\}.
\]
By semialgebraicity it has at most $C_6$ components, intervals
or points. For a sufficiently large $C_5$, if a tube meets the
region at time $t$, then $t\in I_T$. More generally, if a
cube of side $r$ meets both the region and the tube, $I_T$
contains an interval of length $\gtrsim r$ about the time of
a region point in the cube. This follows from the speed and
Lipschitz bounds, with slack in $C_5$. Hence if
$|I_T|\asymp R/H$ the number of such cubes is $O_{\rm old}(r/H)$.
Indeed the time intervals of length comparable to $r$
just associated to these grid cubes have bounded overlap.
At any one time all the corresponding cubes lie within $O(r)$
of the same axis point. The constants $C_5,C_6$ depend only
on earlier fixed choices.

\subsection*{The terminal estimate}
Take $0\le j<m/2$. For an estimate without the refinement
we may also take \eqref{border}. Cover by lattice balls
$B_\ell$ of radius $\rho=R/K$, $K\ge2$, with bounded
overlap and $b\ll\rho$. Retain the tubes meeting the region
in each ball. A tube is good there if
\begin{equation}\label{angle}
            \ang(N_T,T_z)\le b/\rho
\end{equation}
for every $z\in Z\cap 2B_\ell$ within $C_4 b$ of its axis,
for a fixed large $C_4$. Each tube is exceptional, meaning
it is retained but fails this test, on $O_{\rm old}(1)$ balls,
independently of $K$. This is part 2 of Lemma~\ref{geofact}
with thickness $C_4b$ and angle $b/\rho$.

Expand the product in each ball according to the two types.
If at least one family is good, apply Proposition~\ref{wall}.
For each relevant grid cube $Q$ of side $r$, choose a witness
$z_Q\in Z$ for a point in the region, the cube and the ball.
It lies in $2B_\ell$ and within $C_4 b$ of the axes of all
incident tubes. Take
\[
 U_Q\subset\left(T_{z_Q}+
           \spn\{n_i:i\text{ is far}\}\right)^\perp,\quad
                         \dim U_Q=h .
\]
As for $U$, this plane is near a subspace of $W_0$. Thus
\eqref{angle} gives \eqref{narrow} with $C_2=\lambda K$.
A cube occurs in boundedly many balls since $r\ll\rho$.
Separate occurrences into boundedly many lists without
repeated cubes, with the selections for their respective balls.

For the refined estimate we further sort family one, whether good
or exceptional, by $|I_T|\asymp R/H$ for dyadic $1\le H\lesssim r$,
including lengths $\ge R$ in the first class. In each class let
$\energy_1^0(H)$ be the energy of the distinct tubes over all the balls.
At any fixed time the graph in space is $\kappa_0$-Lipschitz
and has height dimension $h>m/2$. Integrating \eqref{plate}
squared gives
\[
 (R/H)\energy_1^0(H)\lesssim
     \int_{t_0-2R}^{t_0+2R}\sum_{T:\,t\in I_T}e_T\dd t
                \lesssim_{\rm old} R H_B(f_1)^2 ,
\]
where the sum is over first-family tubes. Thus
$\energy_1^0(H)\lesssim_{\rm old}\min(\|f_1\|_2^2,H H_B(f_1)^2)$.
Interpolate the minimum using $q/2$ of the energy exponent
$a$ on the second term. Thus by \eqref{inc}, the portion
for this dyadic class, summed over the balls, is bounded by
\begin{equation}\label{good}
 C_{{\rm old},K} H^{-\lambda_j/k+q/2}
       H_B(f_1)^q\|f_1\|_2^{p-q}\prod_{i=2}^k\|f_i\|_2^p .
\end{equation}
Since $\lambda_j\ge1/(n+k-2)$ here, $q\le q_0$ gives
$q/2<\lambda_j/k$ for every integer $0\le j<m/2$. The classes then sum by the convention of
Section~\ref{intro}, using a disjoint refinement of the balls if needed.
For unrefined purposes use \eqref{inc} with $H=1$ on all
tubes without extra sorting. This also works for
$\lambda_j=0$ and costs a polynomial in $1+K$.

For the product consisting only of exceptional families denote
the incident energies by $e_{ij}$, using $j$ temporarily as the ball index. We have
\begin{equation}\label{exceptions}
                 \sum_j e_{ij}\le C_{\rm old}\|f_i\|_2^2
\end{equation}
independently of $K$. These products are estimated on the child
balls. In dimension zero one uses exactly \eqref{exceptions}
on the bounded list of balls mentioned above, treating all tubes
as exceptional.

Throughout the argument we use
\begin{equation}\label{holder}
 \sum_j\prod_i d_{ij}^{b_i}
        \le\prod_i\left(\sum_j d_{ij}\right)^{b_i}
      \qquad(d_{ij}\ge0,\ b_i>0,\ \sum_i b_i\ge1),
\end{equation}
by H\"older and monotonicity of sequence norms. Consequently the
exceptional products cost $C_{\rm old} C_{\rm ind}K^{-\delta q}$
relative to \eqref{budget}, by \eqref{child} and \eqref{exceptions}.
This can be made arbitrarily small after all preceding choices.
The good products cost a fixed constant independent of $C_{\rm ind}$.

\section{The borderline dimension}\label{bordersec}

Suppose \eqref{border} holds. We use the plane $U$
of dimension $m/2$, the graph \eqref{graphs} and the contact
sets $I_T$ just constructed. The loss of the power of $H$ in
\eqref{inc} when $\lambda_j=0$ is the only reason to continue
the argument at a smaller radius with records.

For each family decide whether $U$ is a repeat as in Section~\ref{history}.
For a family where it is new split the tubes
at $|I_T|=R/H$, where $H\ge2$ will be large. Call the tubes
with $|I_T|\ge R/H$ long. There are at most $2^k$ products.
If some family with a new plane contributes its long tubes,
we can add a record. We first treat the other products. In this argument we will use
the inductive estimate without adding a record whenever the
tubes meeting each of a bounded number of time intervals have
small total energy. We have to construct the intervals using
all the families simultaneously.

\subsection*{Time intervals with small energy}
Suppose every family where $U$ is new uses only short tubes.
Normalize $D_B(f_i)=1$ by homogeneity. Fix $0<\eta<1/2$.
For a family where $U$ is a repeat, we need
\begin{equation}\label{occ}
     \sup_{|t-t_0|\le2R}\sum_{T:\,t\in I_T} e_T\le\eta .
\end{equation}
For \eqref{occ}, apply Lemma~\ref{repeat} at time $t$ to the
spatial slice of \eqref{graphs}. It suffices for every such family that
\begin{equation}\label{occcondition}
              C_{\rm old} H_{\rm prev}^{2}(r/w)^{2\theta}\le\eta ,
\end{equation}
where $H_{\rm prev}$ belongs to the record witnessing the repeat.
This condition is vacuous at the first radius.
At the left endpoint of every component of $I_T$ place mass
$e_T$, and add these measures for all the families. The resulting
measure $\lambda_*$ on $[t_0-2R,t_0+2R]$ has mass at most
$C_{\rm old}$ by \eqref{totbudget} and bounded complexity. Choose
at most $C_{\rm old}/\eta$ cutting times, including the endpoints
of the whole interval, so each intervening open interval has
$\lambda_*$-mass at most $\eta$. For example, take the first
points where the cumulative mass reaches successive multiples
of $\eta$, omitting repetitions. This also works for atoms.

Remove the closed time intervals of radius $2R/H$ around the cuts.
For each gap $(b,b')$ between cutting times consider what remains
in it. For a repeat, a contributing tube either has a
component starting inside $(b,b')$ or satisfies $b\in I_T$.
For a new plane a contributing tube has a component starting inside
the gap since every component has length less than $R/H$. The
ordinary energy of the tubes in each family contributing anywhere
on this remaining piece is therefore at most $2\eta$. Retain
these whole tubes for the entire piece. A fixed number of balls
of radius $R/2$ suffices there. By \eqref{child}, the total
cost relative to $\mathcal B_B$ on all remaining pieces is at most
\begin{equation}\label{repeatcost}
       C_{\rm old} C_{\rm ind}\,\eta^{ka-1-q/2}.
\end{equation}
Indeed we used only the number of gaps and the small energy
bound on each. The exponent is strictly positive.

For each removed time interval use a regular grid of balls of
radius $R/H$ and retain just the tubes meeting the respective
portions. Each tube meets only a bounded number of balls in this
time interval by its speed bound and $r\ll R/H$. Consequently,
\eqref{child} and \eqref{holder} give total relative cost
\begin{equation}\label{shortend}
       C_{\rm old} C_{\rm ind}\,\eta^{-1}H^{-\delta q}.
\end{equation}
All constants preceding the displayed powers are independent
of $\eta,H$.

\subsection*{Adding a plane}
Suppose we have selected the long tubes in a family where
$U$ is new. Fix one such family. In the cell estimate of
Section~\ref{part} take the partition degree parameter $D=K$
large compared with $H$. A drop to a cut now has dimension
$<k+m/2$ and is treated as in Section~\ref{part}. There is no
further borderline case before changing the radius.

In the case of substantial trimmed sign sets also subdivide by
a grid of cubes $Q_l$ of side $R/(10\sqrt n K)$. For a
trimmed sign set $O$ and the current region $\Omega$, use precisely
the selected tubes of family $i$ meeting
\[
                       \Omega\cap O\cap Q_l .
\]
The compact supports imply that this restriction leaves each
sum unchanged on the intersection. Requiring a common point is
essential. A tube passing through $Q_l$ need not meet the
many different sign sets represented in $Q_l$.
With this convention each tube meets $O(K)$ pairs $(O,Q_l)$.
In fact project a point of intersection onto the tube axis.
It has the same sign and lies within $Cr$ of the cube. Split
the axis by the sign polynomials and the grid planes. There
are $O(K)$ pieces in total inside the enlarged ball, each with
boundedly many neighboring cubes. A segment lying in a grid
face is counted on both sides. We take $R$ large for fixed $K$.
It follows that for the selections $\cA_i(O,l)$ just described,
\[
   \sum_O\sum_l\energy_i(\cA_i(O,l))
        \lesssim_{\rm old}K\sum_T
                \weight_r(ru,\omega;t_0)^2 e_T
        \lesssim_{\rm old}K D_B(f_i)^2 .
\]
Here the sum over $T$ is in family $i$. We can therefore repeat
the averaging in \eqref{cell}, counting all the cubes of each
sign set together.
In one substantial sign set, writing $\cA_{ij}$ for the incident
packets in the indicated intersection for grid cube $j$, it gives
\begin{equation}\label{grid}
      \sum_j \energy_i(\cA_{ij})\le C_{\rm old}K^{1-s} D_B(f_i)^2
                      \qquad(1\le i\le k).
\end{equation}
Pass to balls $B'_j$ of radius $R/K$ about the grid centers.
These are the continuations of the present node.

For the distinguished long family of this step each selected
tube has a component of $I_T$ of length at least $R/(C_6 H)$.
Take a common time grid of step $R/(100 C_6 H)$ in
$[t_0-2R,t_0+2R]$.
For ball $B'_j$ discard times within $R/(10 C_6 H)$ of the time
of its center. Each such component still contains a remaining
time. Insert the new record for $U$ with $P=R$, this remaining
list of $O(C_6 H)$ separated times and graphs $F_\tau=F(\cdot,\tau)$.
The factor from the new record is at most $(1+C_5)^{10}$ at the selected packet centers
at scale $r$. Every descendant time at which it is used stays
separated as in \eqref{sep-time}, since subsequent time displacements are at most
$3(R/K)\sum_{\ell\ge0}2^{-\ell}\le 6R/K$, and we take
$K\ge 1000 C_6 H$. The number
of times does not multiply \eqref{carry}. All other families
just keep their old records.

Use \eqref{grid} and \eqref{reexpand} for each grid selection. Suppose on the
continued problems the available bound is $C'\mathcal B_{B'_j}$.
By \eqref{carry}, \eqref{child} in its continuation form, and
\eqref{holder}, the cost for bounding the starting mass is
\begin{align}
 &C_{\rm old} C' K^{s-(s-1)\sum b_i}
       K^{-\delta q}\mathcal B_B
 \le C_{\rm old} C' K^{nq/2}\mathcal B_B .\label{transition}
\end{align}
Here $s=k+m/2$, $(s-1)ka=s$, and the $K^s$ includes the reciprocal
of the mass fraction in the sign set. In \eqref{transition}
the constant is independent of $K,H$ and all earlier radii
ratios. It can depend on the degree used to reach this variety
at this node. This is why we used a minimum over times in
\eqref{oneweight} instead of separating the packet sum into $H$
different waves. Each continuation adds one new plane for one family. There can
be at most $J_*$ such continuations.

\section{Conclusion of the proof}\label{closing}

We give the parameter choices explicitly. Fix the geometry,
all packet constants and the test constants $C_1,\beta,\delta$
first. In particular these are independent of the degrees and
radius ratios. Impose the margins of Section~\ref{childsec}.
Take $0<q\le q_0$. This suffices for \eqref{degree} at every
strict exponent, for \eqref{good}, and for $q<\sigma$ and
$\delta q<p/2$. Write $\epsilon_1=1/(2k(n+k-2))$ for
the uniform gap in the strict cell cases.

Call an application of the induction hypothesis a stop. The
only other passage to a smaller radius is a continuation
\eqref{transition}, which records one new plane. It restarts
the dimension descent at $s=n$. Set $J_*=0$ for odd $m$ and
$J_*=2k$ for even $m$. Between two successive continuations
there are at most $n$ dimension drops. All stops invoke the
original estimate \eqref{refined} with no record assumptions.

For clarity, the alternatives at a fixed radius are as follows.
In the table $j=s+t_f-k$. In the first row we cover the
bounded number of balls of radius $O(b)$ by the same number
of balls of radius $R/K_{\rm end}$, once this last ratio has
been fixed and $R$ is large enough.
\[
\begin{array}{ll}
\text{Case}& \text{Estimate or next operation}\\ \hline
 s=0 &\text{stop by \eqref{exceptions}}\\
 s>0,\quad 2j<m & \text{use \eqref{good} and stop on exceptions}\\
 2j>m\ \text{or}\ (2j=m,\ t_f>0)
           &\text{use \eqref{degree} or decrease the dimension}\\
 2j=m,\quad t_f=0 &
        \text{make time cuts, decrease dimension, or add a record}
\end{array}
\]
In the last row a dimension drop excludes any further record
at this radius. We show that at each depth $d$, the number
of continuations already made, we can obtain a bound
\begin{equation}\label{targetbudget}
        (\zeta C_{\rm ind}+C_{q,\zeta})\,\mathcal B_B
\end{equation}
for any prescribed $\zeta>0$. Here $C_{\rm ind}\ge1$ is the
induction constant on smaller radii than the original radius.
At a continuation the next target $\zeta'$ will be chosen
independently of $q$. All parameters are fixed before taking
the original radius large.

First consider an alternative from which no continuation is
possible, such as a cut to $s<k+m/2$. At a strict exponent
the coefficient of $C_{\rm ind}$ is at most
$C_{\rm old}D^{-\epsilon_1}$ by \eqref{degree}. Choose $D$
large, then treat a dimension drop with this $D$ fixed.
At a terminal estimate or in dimension zero the coefficient
is at most $C_{\rm old}K_{\rm end}^{-\delta q}$ by
\eqref{exceptions} and \eqref{child}. Choose this free ratio
$K_{\rm end}$ last. All other costs, including \eqref{good},
are independent of $C_{\rm ind}$. This gives any prescribed
small coefficient by finite descent, and proves the assertion
for odd $m$.

For even $m$ we keep $q$ free until all possible continuations
have been treated. At depth $d$ choose the degrees for
$s>k+m/2$ successively as above, independently of $q$. A
strict cell case at $s=k+m/2$ is handled the same way.
At the equality case \eqref{border} write
\begin{equation}\label{sizes}
              H_d=\exp(h_d/q),\qquad K_d=\exp(l_d/q).
\end{equation}
The constants before the powers in Section~\ref{bordersec}
are bounded independently of $q,h_d,l_d$ and of the earlier
ratios. Indeed on a fresh ball the geometric construction
starts anew. Equation \eqref{carry} involves only the graph
tolerance of the current visit. Earlier list sizes enter
\eqref{occcondition} explicitly and do not enter the energy
bounds. The constants in the spacing and in \eqref{sep-time} depend only on
earlier geometry. The finitely many powers of fixed constants
in \eqref{child} are uniform for the indicated $q$.

By \eqref{repeatcost} and \eqref{shortend} the two stop
coefficients are bounded in sum by
\[
            C_{\rm old}\big(\eta^{\sigma/2}
                                  +\eta^{-1}e^{-\delta h_d}\big).
\]
Take $\eta$ small and then $h_d$ large to make this as small
as needed. If a continuation is possible, next take $l_d$
so large that
\[
        l_d> h_d+1,\qquad
        \theta l_d>2\max_{0\le i\le d}h_i+1 .
\]
The first inequality guarantees the time separations for small
$q$. At depth $d+1$ the left side of \eqref{occcondition}
is bounded by
\[
       C_{\rm old}\exp\big((2\max_{i\le d}h_i-\theta l_d)/q\big)
\]
because $r/w=K_d^{-1/2}$. Thus it will be smaller than the
next fixed $\eta$, however small that choice may be.

A continuation multiplies a bound for the next depth by at
most $M_d=C_{\rm old}\exp(nl_d/2)$ by \eqref{transition}.
Prescribe the next tolerance $\zeta'\le\zeta/(4M_d)$.
This recursive prescription terminates by depth $J_*$,
where there can be no new plane. One may take common maxima
of the constants and minima of the tolerances at each depth.
In these choices include the reciprocal fractions from each
selection and the bounded costs of finite product expansions
in $C_{\rm old}$. More explicitly, a restriction to a retained
fraction uses the maximum of the resulting bounds times its
reciprocal fraction. At a stop one can demand a coefficient
at most $\zeta/4$ after all these factors. In a sum of good
and exceptional terms only the exceptional term stops, and
\eqref{holder} or \eqref{grid} has already accounted for the
sum over balls. The two estimates on time intervals were
added above. This gives \eqref{targetbudget} by backward
substitution.

Now choose $q$ small enough for all these finitely many
requirements. For a dimension drop from a partition of degree
$K_d$, the incoming complexity can depend on $q$. Such a
drop is to $s<k+m/2$, so its parameters may be chosen last
as in the no-continuation case. There is no dependence back
on the constants prescribing \eqref{sizes}.

At the initial ball $D_B(f_i)=\|f_i\|_2$. Use $\zeta=1/2$
and take the original radius threshold sufficiently large for
all the preceding finite constructions. Every stop is at most
half the original radius. Increase $C_{\rm ind}$ to cover
the bounded starting radii and twice the fixed remaining
constant. Induction on dyadic ranges proves Proposition~\ref{refine},
and hence Theorem~\ref{main} by Section~\ref{finalstep}. Corollaries~\ref{allp}
and~\ref{quadrics} now give the asserted ranges of exponents.

\section{The case of equal indices}\label{quantsec}

We finish with two observations about the extra assumption
\eqref{signature}. If this assumption is omitted, the preceding
argument still gives all the estimates strictly above the endpoint.
There is also a class of surfaces with arbitrary signature for
which a direct proof of the endpoint is available. We will use
this class to show that the refinement in Proposition~\ref{refine}
can fail even when the endpoint holds.

\subsection*{The estimates above the endpoint}
The result below concerns a wider class of surfaces than
Theorem~\ref{main}. For the surfaces of that theorem the entire
range already follows from \eqref{endpoint} by Corollary~\ref{allp}.
Here we use only the packet decomposition, the comparison of averages
and the partitioning argument through Section~\ref{part}. In
particular the estimate for repeated concentration is unnecessary.

\begin{proposition}
Assume \eqref{trans} and \eqref{invert} and let $p=\pc$.
There exists a fixed $C$ for the given patches such that for $R\ge2$,
\begin{equation}\label{qloss}
      \int_{B_R}\prod_i|E_i g_i|^p
       \le C\exp(C\sqrt{\log R})\,\prod_i\|g_i\|_{L^2(S_i)}^p .
\end{equation}
\end{proposition}

\begin{proof}
In Proposition~\ref{wall}, the sole variable thickness
constant in the present application is $C_2=\lambda K$.
Its cost is polynomial by \eqref{comparison} and
\eqref{chain}. There are at most $1+\lfloor m/2\rfloor$
steps. The slopes and derivative bounds on the graphs, the
angular summations and the determinant estimate are uniform
in $K$.

Use induction with the margins of Section~\ref{childsec}
and the factor
\[
                   F(R)=\exp(C_0\sqrt{\log R}).
\]
At all strict cell exponents choose fixed degrees successively
large enough for contraction, using the monotonicity of $F$.
At \eqref{border}, skip partitioning on that variety
and use the good and exceptional decomposition on balls of
radius $R/K$, with goodness defined by \eqref{angle} alone.
The normal space at a witness is close to a subspace of
$W_0$ since all families are near. The good terms then cost
at most $C_1 K^{C_2'}$ by Proposition~\ref{wall}. In the
terminal alternative use \eqref{inc} for the same conclusion.
Dimension zero needs only the exceptional bound. All implicit
degrees in $C_1,C_2'$ are now fixed independently of $K$.

The exceptional terms at any of these exits have total cost
at most
$C_3' C_{\rm ind} F(R/K)$ on unit inputs, by
\eqref{exceptions}, \eqref{holder} and \eqref{reexpand}.
Here $C_{\rm ind}$ is the constant being proved by induction,
and $C_3'$ is independent of $K$. In fact the transverse
covering is by a fixed number of balls of radius $O(R/K)$
and the tube width remains much smaller than that radius.
All statements hold uniformly for $2\le K\le R^{1/4}$
once $R$ is sufficiently large. The frequency support margin
only improves when $K$ increases. The errors in
\eqref{reexpand} are absorbed directly after summing
the incident energy products, as in \eqref{child} with $q=0$.

Take $K=\exp(\sqrt{\log R})$ for large $R$. Then
\[
    F(R/K)/F(R)
      =\exp\left(\frac{-C_0\log K}
        {\sqrt{\log R}+\sqrt{\log(R/K)}}\right)
                         \le e^{-C_0/2}.
\]
Choose $C_0>C_2'$ large enough that $C_3'e^{-C_0/2}$ is
sufficiently small, including all fixed losses in the finite
dimension descent. Choose the induction constant to absorb
the good terms and the bounded starting radii. This proves
\eqref{qloss}.
\end{proof}

\begin{corollary}
For $2\le k<n$, assumptions \eqref{trans} and \eqref{invert}
alone imply \eqref{range} at every exponent strictly greater
than $\pc$.
\end{corollary}
\begin{proof}
We apply the epsilon removal theorem of Bejenaru
\cite[Theorem 1.1]{Removal}. Its hypotheses are transversality,
some power decay for smooth extension data, and the local
estimate with arbitrarily small power loss at an exponent
at least $2/k$. We have $p>2/k$ and \eqref{qloss} supplies
every such loss, also after taking the $p$th root. On each
small graph, near a normal direction, \eqref{invert} supplies
at least one tangent direction with a uniformly nonzero
second derivative of the phase divided by $|X|$. This uses
symmetry and $m\ge1$. One-dimensional van der Corput in
that direction gives decay $O(|X|^{-1/2})$ for smooth
compactly supported densities. Away from the normals
integrate by parts. This verifies the remaining hypothesis. The exponent
$\infty$ follows directly from Cauchy--Schwarz.
\end{proof}

\subsection*{An endpoint estimate for a class of indefinite surfaces}
Let $m\ge1$ be arbitrary. Write the coordinates in $\R^k\times\R^m$
as $(s_1,\ldots,s_k,y)$ and the dual variables as
$(\xi_1,\ldots,\xi_k,\eta)$.

\begin{proposition}\label{product}
Assume the $i$th patch lies on
\[
        \xi_i=\phi_i(\eta)
\]
with smooth $\phi_i$ and $\det\phi_i''\ne0$ on a compact
enlargement, with no condition on signature. Then
the endpoint estimate \eqref{endpoint} holds. Hence the full
range is again $\pc\le p\le\infty$.
\end{proposition}
The graphs are independent of the other $k-1$ horizontal
frequencies. The normals are proportional to
$(e_i,-\nabla\phi_i)$ and the common tangent space is the graph
$u\mapsto((\nabla\phi_i\cdot u)_i,u)$. Pulling back the
compressed forms to this graph gives nonzero scalar multiples
of $\phi_i''$. Hence these examples satisfy the transversality
and compression assumptions.

\begin{proof}
Write $s_{\widehat i}$ for the variables other than $s_i$.
Absorbing the surface density and taking a partial Fourier
transform in the free variables gives the $i$th wave in the form
\[
 v_i(s,y)=\int e^{i(y\cdot\eta+s_i\phi_i(\eta))}
                      g_i(s_{\widehat i},\eta)\dd\eta ,
 \qquad \|g_i\|_2\lesssim \|f_i\|_{L^2(S_i)} .
\]
Set
\[
       b=kp,\qquad \lambda=\frac{m}{n+k-2},\qquad
       q=\frac{kp}{\lambda}=\frac{2(n+k)}m .
\]
Thus $2/q+m/b=m/2$, $q>2$ and $b>2$.
For each fixed $s_{\widehat i}$ we have
\begin{equation}\label{strich}
      \|v_i\|_{L^q_{s_i}L^b_y}
             \lesssim \|g_i(s_{\widehat i},\cdot)\|_2.
\end{equation}
Indeed, insert a smooth cutoff to a slightly enlarged patch.
The kernel of the operator composed with its adjoint at time
difference $\tau$ is bounded by $C(1+|\tau|)^{-m/2}$ by
stationary phase, uniformly in $y$, after finite subdivision.
The $L^2$ operator norm is bounded by Plancherel.
Interpolation gives decay $|\tau|^{-2/q}$ from $L^{b'}$ to
$L^b$, and the one-dimensional Hardy--Littlewood--Sobolev
inequality gives the $TT^*$ estimate, hence \eqref{strich}.

Put $G_i(s)=\|v_i(s,\cdot)\|_{L^b_y}$ and
$M_i(s_{\widehat i})=\|G_i\|_{L^q_{s_i}}$. Use H\"older in
$y$. For the remaining integral observe that
\[
 \prod_i G_i^p
   =\left(\prod_i (G_i^q M_i^{2-q})^{1/k}\right)^\lambda
      \left(\prod_i (M_i^2)^{1/(k-1)}\right)^{1-\lambda}.
\]
At $M_i=0$ use zero for the corresponding factor. The equality
follows from $\lambda q/k=p$ and
$\lambda/k+(1-\lambda)/(k-1)=p/2$. H\"older in $s$ separates
the two parentheses. The first is integrated by H\"older with
$k$ exponents, using
$\int G_i^q M_i^{2-q}\dd s=\|M_i\|_2^2$. The second is integrated
by the Loomis--Whitney inequality \cite{LW}. We obtain
\[
   \int_{\R^n}\prod_i |v_i|^p\lesssim
   \int_{\R^k}\prod_i G_i^p
     \le\prod_i\|M_i\|_2^p\lesssim\prod_i\|f_i\|_2^p ,
\]
as claimed. For general phases the free horizontal frequency
variables may enter $\phi_i$, and the slice bound
\eqref{strich} for fixed $s_{\widehat i}$ does not follow
by this argument.
\end{proof}

\subsection*{Failure of the refinement for a form with equal indices}

Let $m=2b$ and set
\[
       h_i(\xi,\alpha,\beta)
           =d_i\cdot\xi+\alpha\cdot\beta,\qquad
       \xi\in\R^{k-1},\quad \alpha,\beta\in\R^b,
\]
with small affinely independent $d_i$. The horizontal normals
$(-d_i,1)$ are a basis. By using their dual coordinates and
changing signs if needed this is a special case of Proposition~\ref{product}.
Indeed use $\tau-d_i\cdot\xi$, $1\le i\le k$, as
the new horizontal frequency coordinates, where $\tau$ is the
frequency dual to $t$. At the central tuple the vertical Hessian is
$\left(\begin{smallmatrix}0&I\\I&0\end{smallmatrix}\right)$,
which is invertible but vanishes as a quadratic form on the
first $b$-plane. For $1\le L\le\sqrt R$ take the spatial Fourier transforms of the initial data to
be unit normalized indicators of boxes of widths
\[
        c/R\quad\text{in }\xi,\qquad c/L\quad\text{in }\alpha,
                   \qquad cL/R\quad\text{in }\beta .
\]
On a fixed small multiple of the physical box
\[
    |x|,|t|\le R,\qquad |y_1|\le L,\qquad |y_2|\le R/L
\]
each wave is $\gtrsim R^{-(k+b-1)/2}$ by positivity of the
real part after taking $c$ small. The volume is comparable
to $R^{k+b}$ and $kp(k+b-1)/2=k+b$. Hence the left side of
\eqref{refined} on $B(0,R)$ is bounded below uniformly in $L$.

We show that the refinement itself is false in this example.
Set $L=1$. Let $P$ be any test of Section~\ref{propsec} and $r=\sqrt R$.
The last height space $U$ has dimension $>b$, so it contains
a unit vector $v$ entirely in the $y_2$ coordinates. Project the
last graph onto this direction and write the resulting scalar
distance $d_{v,G}$. Use $w(z)=(1+d_{v,G}(z)/r)^{-10}$.
As in Lemma~\ref{sep}, conjugate the masks to the last time.
They act at scales at most $r$ and are bounded with this
weight by \eqref{mask}, the spatial weighted frame comparison
and Schur's test. The last multiplier is bounded by $w$.
Thus
\[
              \|P f_1\|_2\le C^d\|w \propag_1(t_d)f_1\|_2 .
\]
The frequency support along $v$ always has length $O(1/R)$.
Cauchy--Schwarz in this one frequency for each fixed coordinate
in $v^\perp$, then integration against $w^2$ in the $v$
coordinate, gives
\[
       \|w \propag_1(t_d)f_1\|_2^2\lesssim (r/R)\|f_1\|_2^2 .
\]
With $C_1$ sufficiently large this proves
$\mathcal N_B(f_1)\lesssim R^{\delta-1/4}=o(1)$. Hence
\eqref{refined} fails for every $q>0$ with the indicated
$\delta$. The global endpoint for these examples follows from
Proposition~\ref{product}. Thus the failure of the refinement
does not decide the endpoint under \eqref{trans} and \eqref{invert}
alone.

\section{Acknowledgements}
AI tools were used in developing the argument, checking calculations
and preparing the manuscript.

\end{document}